\documentclass[letterpaper,11pt]{article}
\usepackage{amsmath,amssymb,amsfonts,amsthm}
\usepackage{setspace}
\usepackage{bbm}
\usepackage{color}
\usepackage{enumerate}
\usepackage{mathrsfs}
\usepackage{soul} % to cross out text
\usepackage{cancel} % to cross out formulas
\usepackage[longnamesfirst]{natbib}
\usepackage[bottom]{footmisc}
\usepackage{graphicx}
\usepackage{subcaption}
\usepackage{hyperref}
\usepackage{cleveref}
\usepackage[shortlabels]{enumitem}
\usepackage[usenames,dvipsnames,svgnames,table]{xcolor}
\usepackage{multirow}
\usepackage[margin=1.2in]{geometry}
\usepackage{enumitem}
\usepackage{appendix}
\usepackage{authblk}

\theoremstyle{definition}
\newtheorem{example}{Example}
\newtheorem{remark}{Remark}
\theoremstyle{plain}

\newtheorem{theorem}{Theorem}
\newtheorem{lemma}{Lemma}
\newtheorem{proposition}{Proposition}
\newtheorem{assumption}{Assumption}

\newtheorem{corollary}{Corollary}
\newtheorem{definition}{Definition}

\crefname{assumption}{Assumption}{Assumptions}
\crefname{subassumptioni}{Assumption}{Assumptions}
\crefname{section}{Appendix}{Appendices}

\newlist{subassumption}{enumerate}{1}
\setlist[subassumption,1]{
  label=(\roman*),   % 1, 2, ...
  ref=\theassumption(\roman*), % 1.1, 1.2, ...
  leftmargin=2em
}

\crefname{condition}{Condition}{Conditions}
\crefname{subconditioni}{Condition}{Conditions}

\newlist{subcondition}{enumerate}{1}
\setlist[subcondition,1]{
  label=(\roman*),   % 1, 2, ...
  ref=\thecondition(\roman*), % 1.1, 1.2, ...
  leftmargin=2em
}

\crefname{proposition}{Proposition}{Propositions}
\crefname{subpropositioni}{Proposition}{Propositions}

\newlist{subproposition}{enumerate}{1}
\setlist[subproposition,1]{
  label=(\roman*),
  ref=\theproposition(\roman*),
  leftmargin=2em
}

\crefname{lemma}{Lemma}{Lemmas}
\crefname{sublemmai}{Lemma}{Lemmas}

\newlist{sublemma}{enumerate}{1}
\setlist[sublemma,1]{
  label=(\roman*),
  ref=\thelemma(\roman*),
  leftmargin=2em
}

\newcommand{\E}{\operatorname{\mathbb{E}}}
\newcommand{\V}{\operatorname{\mathbb{V}}}

\newcommand{\R}{\mathbb{R}}
\newcommand{\G}{\mathbb{G}}

\newcommand{\weakto}{\rightsquigarrow}
\newcommand{\Tau}{\mathcal{T}}
\newcommand\independent{\protect\mathpalette{\protect\independenT}{\perp}}
\def\independenT#1#2{\mathrel{\rlap{$#1#2$}\mkern2mu{#1#2}}}

\newcommand{\N}{\mathbb{N}}

\newcommand{\Prob}{\mathbb{P}}

\hypersetup{
     colorlinks   = true,
     citecolor    = blue!50!black,
     urlcolor     = blue!50!black,
     linkcolor    = blue!50!black
}

\title{\textbf{
     Comment on ``Complex Sampling Designs: Uniform Limit Theorems and Applications"}\footnote{
     We appreciate helpful comments from Yuehao Bai and Tim Armstrong. Email: ipopov@usc.edu
}
}

\date{\today}

\author{\text{Ivan Popov}}

\affil{Department of Economics, University of Southern California}

\begin{document}

\maketitle

\begin{abstract}  
\linespread{1.2}

We comment on the results from \citet{han2021complex} (HW21), namely their maximal inequality for the Horvitz–Thompson empirical process, which is a central tool in establishing uniform limit theorems for the latter. 
A counterexample is provided, as well as a discussion of why the inequality cannot be satisfied under the general conditions. 
We provide a sufficient condition, conditional subgaussianity of the design vector, verify that it is satisfied in a number of sampling designs, and prove the maximal inequality under the additional assumption. We also suggest a strategy to generalize the subsequent uniform limit theorems by posing conditions on a reference design and ask that the actual design is contiguous with respect to the reference. Finally, we show that covariance formula for finite-dimensional convergence results from HW21 is not valid in general and suggest a corrected version.   

\medskip 


\medskip

\end{abstract}

\newpage

\section{Introduction}
\citet{han2021complex} (HW21) study local and global uniform limit theorems for the Horvitz–Thompson empirical process. Their main results, Theorems 3.1 and 3.2, show that the Horvitz–Thompson empirical process
\[
    \mathbb{G}_N^{\pi}f \equiv \sqrt{N}(\mathbb{P}_N^{\pi}-P)f \equiv  \frac{1}{\sqrt{N}}\sum_{i=1}^N (\frac{\xi_i}{\pi_i}f(Y_i) - Pf)
\]
satisfies Glivenko–Cantelli and Donsker theorems if the original empirical process $\G_N \equiv \sqrt{N}(\mathbb{P}_n - P)$ does\footnote{For the Donsker theorem, an additional necessary condition is the convergence of the marginals of $\mathbb{G}_N^{\pi}$.}, placing essentially no restrictions on the selection variables $\xi^{(N)}$ except for independence from the data $Y^{(N)}$ conditional on the covariates $Z^{(N)}$ and a couple of weak conditions on the unconditional distribution of $\sum_i (\xi_i/\pi_i - 1)$, where $\pi_i = \E[\xi_i|(Z_i)_i]$. The key tool to establish uniform limit theorems is a maximal inequality which bounds the complexity of the Horvitz–Thompson empirical process by that of the original empirical process. We show that if the conditional distribution of $\xi^{(N)}$ is unrestricted, then one can construct a counterexample where all original assumptions of HW21 are satisfied yet neither the maximal inequality nor the limit theorems hold. Next, we provide a sufficient condition: conditional subgaussianity of $(\xi_i/\pi_i)_{i=1}^N$, which allows us to restore the maximal inequality and consequently the uniform limit theorems. We show that our condition holds if the design vector is negatively associated (\citet{joag1983negative}), and, using it, we verify that the condition is satisfied in a number of designs from the literature. We also suggest a couple of generalizations of our condition, allowing our methods to be applied to a wider range of designs. Finally, we show that Proposition 3.4 from HW21 which allows to prove finite-dimensional convergence of HT process and find its asymptotic covariance is not valid as stated, and suggest a corrected version.\\
\\
The rest of the paper is organized as follows.
Section \ref{sec:framework} introduces the setup and original assumptions of HW21.
Section \ref{sec:counterexample} provides a counterexample to the maximal inequality from Proposition C.1 of HW21.
Section \ref{sec:correction} provides an additional assumption under which the maximal inequality can be established as well as its generalizations, along with finite-dimensional convergence results.  Section \ref{sec:examples} verifies the conditions for a number of designs.
Section \ref{sec:conclusion} concludes.
All proofs are given in the Appendix.\\
\\
\textit{Notation}: For $n\in\mathbb{N}$, $[n] = \{1,\dots,n\}$. For $x\in \mathbb{R}^n$, $\Vert x \Vert_p$ denotes the usual $\ell_p$ norm on $\mathbb{R}^n$. For any sequence $X_1,\dots,X_n$ with $X_i \in \mathcal{X}$, $X^{(n)} \in \mathcal{X}^n$ denotes the column vector collecting $X_i$. For $p\ge 1$ and a real-valued measurable function $f$ on $(\mathcal{X}, \mathcal{A},P)$, $\Vert f \Vert_p = (P|f|^p)^{1/p}$ and  $\Vert f \Vert_{\infty} = \sup_{x\in\mathcal{X}}|f(x)|$. $f$ is called $P$-centered if $Pf=0$. For two probability measures $P,Q$, $D_{KL}(P\Vert Q)$ denotes KL-divergence, with the convention $D_{KL}(P\Vert Q) = \infty$ if $ P\ll Q$ does not hold Let $(\mathcal{F},\Vert \cdot \Vert)$ be a subset of the normed space of real functions $f : \mathcal{X}\to\mathbb{R}$. Following \citet{han2021complex}, we assume $\mathcal{F}$ is at most countable. For $p\ge 1$ and $\Phi:\mathcal{F}\to\mathbb{R}$, we write $\Vert\Phi(f)\Vert_{p,\mathcal{F}} = \Vert\Phi\Vert_{p,\mathcal{F}}=(\E \sup_{f\in\mathcal{F}}|\Phi(f)|^p)^{1/p}$. For $\delta > 0$, denote $\mathcal{F}_{\delta,p} \equiv \{f-g: f,g\in\mathcal{F}, \Vert f-g \Vert_p \le \delta\}$.
\\
Throughout the text, $\varepsilon_1,\dots,\varepsilon_n$ denote i.i.d. Rademacher random variables defined on a product extension of the original probability space so that they are independent of all other random variables. Similarly, $g_1,\dots,g_n$ are i.i.d. standard normal random variables, also independent of everything else. For $T\subset \mathbb{R}^n$, denote $b(T) = \E \sup_{t\in T}\sum_{i}\varepsilon_i t_i$ and $g(T) = \E \sup_{t\in T}\sum_{i}g_i t_i$. For a metric space $(K,d)$, let $\gamma_{\alpha}(K,d)$ denote the generic chaining $\gamma$-functional: $\gamma_{\alpha}(K,d) = \inf_{\Tau} \sup_t \sum_{n \ge 0}2^{n/\alpha}d(t,T_n)$, where $\Tau = (T_n)_{n\ge 0}$ ranges over all admissible sequences of subsets of $K$; see \citet{talagrand2022upper} for details. $C_x$ denotes a generic absolute constant that depends only on a variable/parameter $x$, whose value may change from line to line unless specified otherwise. Similarly, $C, C_0, C_1$ denote absolute constants independent of any particular variable. For 2 random variables $X$ and $Y$, $X \independent Y$ means $X$ and $Y$ are independent.

\section{Setup}\label{sec:framework}
The setup and notation follow HW21 almost exactly. Let $U_N = [N]$, and $\mathcal{S}_n= \{\{s_1,\ldots,s_k\}: k \leq N, s_i \in U_N, s_i\neq s_j,\forall i\neq j\}$ be the collection of subsets of $U_n$. We also adopt the same super-population framework: Let $\{(Y_i,Z_i) \in \mathcal{Y}\times \mathcal{Z}\}_{i=1}^N$ be i.i.d. superpopulation samples defined on a probability space $(\mathcal{X},\mathcal{A},\Prob_{(Y,Z)})$, where $Y^{(N)}$ is the vector of outcomes, and $Z^{(N)}$ is an auxiliary vector, also called a vector of covariates. A sampling design is a function $\mathfrak{p}: \mathcal{S}_N\times \mathcal{Z}^{\otimes N}\to [0,1]$ such that 
\begin{enumerate}
	\item for all $s \in \mathcal{S}_N$, $z^{(N)}\mapsto \mathfrak{p}(s,z^{(N)})$ is measurable,
	\item for all $z^{(N)} \in \mathcal{Z}^{\otimes N}$, $s\mapsto \mathfrak{p}(s, z^{(N)})$ is a probability measure.
\end{enumerate}
 We use the probability space that combines the superpopulation and the design space in a product space $({\mathcal{S}}_N\times \mathcal{X},  \sigma({\mathcal{S}}_N)\times \mathcal{A}, \Prob)$; see \citet{han2021complex,boistard2017functional}. To simplify notation, we denote the marginal law of $Y$ by $P$. For $f \in \mathcal{F}$, we denote $\mu_f(z) =\E [f(Y)|Z=z]$.\\
\\
Given $(Y^{(N)},Z^{(N)})$ and a sampling design $\mathfrak{p}$, let $\{\xi_i\}_{i=1}^N \equiv \xi^{(N)}\subset [0,1]$ be random variables defined on $({\mathcal{S}}_N\times \mathcal{X},  \sigma({\mathcal{S}}_N)\times \mathcal{A}, \Prob)$ with  $\pi_i\equiv \pi_i(Z^{(N)})\equiv \E[\xi_i|Z^{(N)}]$, typically called first-order inclusion probabilities, and $\pi_{i,j} \equiv \E[\xi_i\xi_j|Z^{(N)}]$ are referred to as second-order inclusion probabilities. We assume that $\xi^{(N)}$ is independent of $Y^{(N)}$ conditionally on $Z^{(N)}$.\\
\\
The Horvitz–Thompson empirical process at $f \in \mathcal{F}$ is defined as 
\begin{equation}\label{eq:ht_def}
    \mathbb{G}_N^{\pi}f \equiv \sqrt{N}(\mathbb{P}_N^{\pi}-P)f \equiv  \frac{1}{\sqrt{N}}\sum_{i=1}^N (\frac{\xi_i}{\pi_i}f(Y_i) - Pf).
\end{equation}
We now state the original assumptions of HW21 as well as the maximal inequality used to derive uniform limit theorems for the Horvitz–Thompson empirical process.
\begin{assumption}[Assumption A, HW21]\label{ass:hw_a2}
    \begin{subassumption}
        \item \label{ass:bound_zero} $\min_{i}\pi_i \ge \pi_0 > 0$.
                \item \label{ass:lln_treat} $\sum_{i=1}^N (\frac{\xi_i}{\pi_i} - 1) = o_\mathfrak{p}(N)$.
        \item \label{ass:clt_treat} $\sum_{i=1}^N (\frac{\xi_i}{\pi_i} - 1) = O_{\mathfrak{p}}(N^{1/2})$.
        \end{subassumption}
\end{assumption}
\begin{proposition}[Proposition C.1, HW21]\label{prop:hw_propc1}
    Suppose \Cref{ass:bound_zero} holds. Then for any countable class $\mathcal{F}$ and $p\ge 1$,
   \begin{equation}\label{eq:hw_propc1}
       \left\Vert \sum_{i=1}^N \frac{\xi_i}{\pi_i}(f(Y_i) - Pf) \right\Vert_{p,\mathcal{F}} \le \frac{C}{\pi_0} \left\Vert \sum_{i=1}^N (f(Y_i) - Pf) \right\Vert_{p,\mathcal{F}}.
   \end{equation}
\end{proposition}
Note that the Horvitz–Thompson empirical process can be written as
\begin{equation}\label{eq:ht_process_decomposition}
    \mathbb{G}_N^{\pi}f =  \frac{1}{\sqrt{N}}\sum_{i=1}^N \frac{\xi_i}{\pi_i}(f(Y_i) - Pf) + \frac{1}{\sqrt{N}}Pf\sum_{i=1}^N (\frac{\xi_i}{\pi_i} - 1).
\end{equation}
Thus, if \Cref{prop:hw_propc1} were true, then the complexity of $\mathbb{G}_N^{\pi}$ could be bounded by the complexity of the usual empirical process $\G_N$. In particular, this implies a Glivenko-Cantelli theorem for $\Prob^{\pi}_N - P$, i.e. $\sup_{f\in\mathcal{F}}|(\Prob^{\pi}_N - P)f|=o_{\Prob}(1)$, if \Cref{ass:lln_treat} holds (so that the appropriately normalized second term in \ref{eq:ht_process_decomposition} is $o_{\Prob}(1)$) and if $\mathcal{F}$ is $P$-Glivenko-Cantelli. \Cref{prop:hw_propc1} also implies a Donsker theorem for $\mathbb{G}_N^{\pi}$, i.e. $\mathbb{G}_N^{\pi} \weakto \G^{\pi}$ in $\ell^{\infty}(\mathcal{F})$ for some tight $\G^{\pi} \in \ell^{\infty}(\mathcal{F})$, if \cref{ass:clt_treat} holds, $\mathcal{F}$ is $P$-Donsker, $\Vert Pf\Vert_{\mathcal{F}}<\infty$ and the finite-dimensional distributions of $\mathbb{G}_N^{\pi}$ converge to those of a Gaussian process $\G^{\pi}$. We state these Glivenko-Cantelli and Donsker theorems for the Horvitz–Thompson process for convenience, and refer the reader to HW21 for details:

\begin{theorem}[Theorem 3.1 from HW21]\label{th:gc_hw21}
    Suppose \Cref{ass:bound_zero,ass:lln_treat} hold. If $\mathcal{F}$ is $P$-Glivenko-Cantelli with $PF < \infty$ for some measurable envelope $F$, then
    \[
    \sup_{f\in\mathcal{F}}|(\Prob^{\pi}_N - P)f| = o_{\Prob}(1).
    \]
\end{theorem}

\begin{theorem}[Theorem 3.2 from HW21]\label{th:d_hw21}
    Suppose \Cref{ass:bound_zero,ass:clt_treat} hold. Furthermore, assume that
    \begin{subassumption}
        \item $\G^{\pi}_N$ converges finite-dimensionally to a Gaussian process $\G^{\pi}$.
        \item  $\mathcal{F}$ is $P$-Donsker.
    \end{subassumption}   
    Then $\G^{\pi}$ admits a tight measurable version in $\ell^{\infty}(\mathcal{F})$ for which, using the same notation,
    \[
    \G^{\pi}_N \weakto \G^{\pi}\quad \text{in}\,\,\ell^{\infty}(\mathcal{F}).
    \]
\end{theorem}

\section{Counterexample to \Cref{prop:hw_propc1}}\label{sec:counterexample}
In this section, we provide a counterexample to \Cref{prop:hw_propc1}, in which \Cref{ass:bound_zero} is satisfied, as are \Cref{ass:lln_treat,ass:clt_treat}. We provide intuition on why \Cref{prop:hw_propc1} is not true if no assumptions on the conditional distribution of $\xi^{(N)}$ are imposed apart from independence from $Y^{(N)}$ and show which steps in the original proof are not valid.\\
\\
Let $(Z_i)_{i=1}^N$ be an i.i.d. sample such that $Z_i$ is Rademacher.
Set $Y_i = Z_i$. Then $(Y_i,Z_i)$ are i.i.d., with $\E Y_i = 0, \E Y_i^2 = 1$. Next, let $V$ be a Rademacher r.v. independent of everything else, and set
\[
\xi_i \equiv \mathbf{1}\{Z_i = V\} \equiv \frac{1 + VZ_i}{2}.
\]
Intuitively, after $Z^{(N)}$ has been realized, a fair coin is tossed and, depending on its outcome, either all units with $Z_i = 1$ are selected or all units with $Z_i = -1$ are.  This corresponds to a design
\[
\mathfrak{p}(s,z^{(N)}) = \frac{1}{2}\mathbf{1}\{s = s_+(z^{(N)})\} + \frac{1}{2}\mathbf{1}\{s = s_{-}(z^{(N)})\},
\]
where $s_+(z^{(N)}) = \{i\,:\, z_i = 1\},\, s_-(z^{(N)}) = \{i\,:\, z_i = -1\}$. Then $s\mapsto \mathfrak{p}(s,z^{(N)})$ is a probability measure, and $z^{(N)}\mapsto \mathfrak{p}(s,z^{(N)})$ is measurable. Conditionally on $Z^{(N)}$, $\xi^{(N)}$ is a function of $V$ and $Y^{(N)}$ is degenerate, so conditional independence holds\footnote{We present a counterexample with a non-degenerate conditional distribution of $Y_i$ in \Cref{app:counterexample_non_degen}.}. Furthermore, $\pi_i = \E[\xi_i\mid Z^{(N)}] = 1/2$, so \Cref{ass:bound_zero} is satisfied, whereas
\[
\sum_{i=1}^N (\frac{\xi_i}{\pi_i} - 1) = V\sum_{i=1}^N Z_i,
\]
and because $V$ is independent of $Z^{(N)}$ and $\E Z_i = 0$, \Cref{ass:lln_treat} is satisfied by the WLLN, and \Cref{ass:clt_treat} is satisfied by the standard CLT.\\
\\
Let $\mathcal{F} = \{f\}$ with $f(y) = y$, and set $p=2$. Then
\[
\sum_{i=1}^N (f(Y_i) - Pf) = \sum_{i=1}^N Z_i \equiv S_N.
\]
Note that $\E S_N = N\E Z_i = 0$ and $\E S_N^2 = N\E Z_i^2 = N$. As for the weighted process, 
\[
\sum_{i=1}^N \frac{\xi_i}{\pi_i} (f(Y_i) - Pf) = \sum_{i=1}^N (1+VZ_i)Z_i = \sum_{i=1}^N Z_i + V N \equiv S_N + V N.
\]
Because $\E V = 0$, we have $\E(S_N + V N) = 0$. Next, using the independence of $V$, 
\begin{flalign*}
    \E (S_N + V N)^2 &= \E S_N^2 + N^2 =  N + N^2.
\end{flalign*}
If \Cref{prop:hw_propc1} were true, the universal constant $C$ would be such that
\[
N^2 + N \le (2C)^2 N  \iff C \ge \frac{\sqrt{N + 1}}{2},
\]
which is a contradiction. Note that the Horvitz-Thompson process equals
\[
\G^{\pi}_Nf = \frac{1}{\sqrt{N}}(S_N + VN) = \G_{N}f + \sqrt{N}V.
\]
Because $N^{-1}S_N \to 0$ a.s. by the SLLN, we obtain  
\[
|N^{-1}(S_N + V N)| \to |V| = 1 \quad a.s.,
\]
while $\E N^{-1}(S_N + V N) = 0$, so the Glivenko-Cantelli theorem fails. Furthermore, 
\[
|\G^{\pi}_Nf| = N^{1/2}|N^{-1}(S_N + V N)| \to \infty\quad a.s.,
\]
so the central limit theorem also fails\footnote{Note that \Cref{th:d_hw21} assumes that $\G^{\pi}_N$ converges finite-dimensionally, a condition which is not satisfied in our example. It's possible to modify this example to construct an actual counterexample to the Donsker theorem of HW21; see \Cref{app:counterexample_donsker}.}. Intuitively, even though the unconditional distribution of $(\xi_i/\pi_i)_i$ has thin tails as a translation of a vector of i.i.d. Rademacher random variables multiplied by $V$, another Rademacher variable, for a fixed $Z^{(n)}$, the vector $(\xi_i/\pi_i)_i$ does not concentrate around its mean enough to control the weighted process using the original one because $V$ correlates all of the $N$ summands, so that a term of order $N$ survives the averaging and does not vanish asymptotically.\\
\\
We now demonstrate which section of the original proof of the maximal inequality is not valid. Proposition C.1 from HW21 invokes essentially the same maximal inequality from \citet{han2019convergence} (Proposition 5), where $\xi^{(N)}$ and $Y^{(N)}$ are assumed to be unconditionally independent. One of the main steps in the proof of the latter result involves reordering the terms in the weighted process and using exchangeability of the data vector: if $Y^{(N)}$ and $\xi^{(N)}$ are independent and $\pi$ is a permutation of $[N]$ such that $\xi_{\pi(i)} = \xi_{(i)}$, where $\xi_{(1)} \ge \xi_{(2)} \ge \dots \ge \xi_{(N)}$ are the reversed order statistics of $\xi^{(N)}$, then, conditionally on $\xi^{(N)}$, the permutation is non-random and hence
\begin{equation}\label{eq:hw18_exch}
        \E_{Y} \sup_{f \in \mathcal{F}}\left|\sum_{i} \xi_i f(Y_i)\right|  = \E_{Y} \sup_{f \in \mathcal{F}}\left|\sum_{i} \xi_{(i)} f(Y_{\pi(i)})\right| =  \E_Y \sup_{f \in \mathcal{F}}\left|\sum_{i} \xi_{(i)} f(Y_{i})\right|,
\end{equation}
where $\E_Y$ denotes expectation only w.r.t. $Y^{(N)}$; the last inequality uses the independence of $Y^{(N)}$ and $\xi^{(N)}$ and the exchangeability of $Y^{(N)}$, which is implied if $(Y_i)_i$ is i.i.d. However, if $Y^{(N)}$ and $\xi^{(N)}$ are only independent conditionally on $Z^{(N)}$, then the last step fails: let $Z^{(N)} = z^{(N)}$. Then, because $(Y_i,Z_i)_i$ are i.i.d. and $Y^{(N)}$ is independent of $\xi^{(N)}$ given $Z^{(N)}$,
\[
\mathcal{L}(Y_1,\dots,Y_N\mid \xi^{(N)}, Z^{(N)}=z^{(N)}) = \bigotimes_{i=1}^n \mathcal{L}(Y_i\mid Z_i = z_i, \xi^{(N)}),
\]
whereas
\begin{flalign*}
    \mathcal{L}(Y_{\pi(1)},\dots,Y_{\pi(N)}\mid \xi^{(N)}, Z^{(N)}=z^{(N)}) &= \bigotimes_{i=1}^n \mathcal{L}(Y_{\pi(i)}\mid Z_{\pi(i)} = z_{\pi(i)}, \xi^{(N)})\\ 
    &= \bigotimes_{i=1}^n \mathcal{L}(Y_{i}\mid Z_{i} = z_{\pi(i)}, \xi^{(N)}),
\end{flalign*}
so the last equality in \ref{eq:hw18_exch} is not justified because it changes the conditioning set. Furthermore, because independence holds conditional on $Z^{(N)}$, $f(Y_i)$ should be centered using its conditional mean instead of the unconditional one.
\section{Uniform limit theorems and corrected proposition}\label{sec:correction}

We provide an additional condition on the design variables $\xi^{(N)}$ which allows us to prove a corrected version \ref{eq:hw_propc1}. We also demonstrate that this condition is satisfied in a number of designs from the literature.
\begin{definition}\label{def:subg}
    Let $\mathcal{G}$ be a sigma-algebra. $V^{(N)}$ is called subgaussian
    conditional on $\mathcal{G}$ if there is a finite
    $\mathcal{G}$-measurable $B_N > 0$ such that
    \[
     \E \left[\left.\exp\left( \sum_{i=1}^N (V_i - \E[V_i|\mathcal{G}])
     a_i\right)\right| \mathcal{G}\right] \le
     \exp\left(\frac{B_N^2\Vert a \Vert_2^2}{2}\right),\quad
     \forall a\in\mathbb{R}^N,\quad a.s.
    \]
    If $\mathcal{G} = \sigma(Z^{(N)})$, we say that $V^{(N)}$ is
    subgaussian conditional on $Z^{(N)}$ and write $B_N\equiv B_N(Z^{(N)})$.
\end{definition}

\begin{assumption}\label{ass:subg}
    $\left(\frac{\xi_i}{\pi_i}\right)_{i=1}^N$ is uniformly subgaussian conditional on $Z^{(N)}$: it's subgaussian conditional on $Z^{(N)}$ for each $N$ with parameter $B_N$ and there is a deterministic $B > 0$ such that $\sup_N B_N \le B$ a.s.
\end{assumption}
We can now state a corrected version of \Cref{prop:hw_propc1}:
\begin{proposition}\label{prop:hw_prop_correct}
    Suppose \Cref{ass:bound_zero,ass:subg} hold. Then for any countable class $\mathcal{F}$ and $p\ge 1$,
   \begin{equation}\label{eq:hw_propc1_correct}
 \left\Vert \sum_{i=1}^N \frac{\xi_i}{\pi_i}(f(Y_i) - Pf) \right\Vert_{p,\mathcal{F}} \le (C_1 B\sqrt{p} + \pi_0^{-1}C_2 + 1)  \left\Vert \sum_{i=1}^N (f(Y_i) - Pf) \right\Vert_{p,\mathcal{F}}, 
   \end{equation}
   where $C_1, C_2$ are universal constants.
\end{proposition}
We now schematically outline the proof strategy, and leave the details to \Cref{app:hw_prop}. Let $S_w(f) = \sum_{i=1}^N \frac{\xi_i}{\pi_i}(f(Y_i) - Pf)$ and $S(f) = N(\Prob_N - P)f$. Then $S_w$ can be decomposed into 3 terms:
\begin{flalign*}
    R_w(f) &= \sum_{i=1}^N \frac{\xi_i}{\pi_i} (f(Y_i) - \mu_f(Z_i)),\\
    D_w(f) &= \sum_{i=1}^N \left(\frac{\xi_i}{\pi_i}-1\right) (\mu_f(Z_i)-Pf),\\
    D(f) &= \sum_{i=1}^N (\mu_f(Z_i)-Pf).
\end{flalign*}
$R_w$ can be bounded by $S$ (in terms of the $\Vert \cdot \Vert_{p,\mathcal{F}}$ seminorm) without any additional assumptions by slightly modifying the original proof of HW21, and $\E [S \mid Z^{(N)}] = D$, so conditional Jensen's inequality also allows us to bound $D$ by $S$. However, $D_w$ is a "multiplier" process with weights dependent both across $i$ and on the entire vector $Z^{(N)}$, so to bound $D_w$ by $D$ one has to assume some form of concentration of the conditional law of $(\xi_i/\pi_i)_i$. In particular, \Cref{ass:subg} implies that, conditional on $Z^{(N)}$, the complexity of $D_w$ can be bounded by the complexity of the canonical Gaussian process. Since $\xi_i \le 1$ and $\pi_i \ge \pi_0$, $\Vert (\xi_i/\pi_i)_i \Vert_{\infty} \le \pi_0^{-1}$, so the complexity of $D_w$ can also be bounded by the maximal $\ell_1$ norm over the "index set" $T \equiv \{(\mu_f(Z_i)-Pf)_i: f\in\mathcal{F}\}$, also conditionally on $Z^{(N)}$. Thus, by the Bednorz-Lata{\l}a theorem (see \citet{bednorz2014boundedness} and Chapter 10 in \citet{talagrand2022upper}) there is a decomposition $T \subset T_1 + T_2$ such that both the $\ell_1$ bound on $T_1$ and the Gaussian bound on $T_2$ are bounded by the Rademacher complexity of $T$. The problem is thus reduced to bounding the corresponding Rademacher process, so by desymmetrizing we get \ref{eq:hw_propc1_correct}.\\
\\
In a wide range of designs, a uniform condition like \Cref{ass:subg} is satisfied and can be relatively easily verified, either directly or by using the sufficient conditions we provide shortly in this section. In that case, \Cref{prop:hw_prop_correct} will hold and the original proofs of uniform limit theorems from HW21 using such a maximal inequality are unchanged (except for requiring \Cref{ass:subg}, and $\Vert Pf\Vert_{\mathcal{F}}<\infty$ for the Donsker theorem). However, \Cref{ass:subg} could still be too stringent for certain applications like high-entropy designs (see \Cref{ex:rej_high_entropy}), as has been shown in a correction note posted by an author of HW21 after an earlier version of this manuscript has been published \citep{han2026correctionscomplexsamplingdesigns}. \Cref{ass:subg} also does not distinguish between the scales necessary to ensure Donsker and Glivenko-Cantelli theorems. Thus, we now weaken the uniform subgaussianity in two ways, allowing our method to be applied in conceptually different settings. Both of the generalization rest on the following lemma, which is also the central tool to establish \Cref{prop:hw_prop_correct}:
\begin{lemma}\label{lem:bern_bound}
    There are absolute constants $C_1,C_2$ such that the following holds.
    Let $V^{(N)} \in \mathbb{R}^N$ be a random vector that satisfies
    $\Vert V \Vert_{\infty} \le M$ a.s. for some $M>0$,
    $\E[V|\mathcal{G}_N] = 0$ a.s., and is subgaussian conditional on a
    sigma-algebra $\mathcal{G}_N$ with parameter $B_N$. Then for any
    $p\ge1$ and any countable family
    $A = \{(a_1(f),\dots,a_N(f)): f\in\mathcal{F}\}$ of
    $\mathcal{G}_N$-measurable random vectors,
    \begin{equation}\label{eq:bern_bound}
       \left(\E\left.\left[\sup_{a\in A}\left|\sum_{i=1}^N V_i a_i\right|^p
       \,\right|\, \mathcal{G}_N\right]\right)^{1/p}\le
       (C_1 B_N \sqrt{p} + MC_2)\;
       \E\left.\left[\sup_{a\in A}\left|\sum_{i=1}^N \varepsilon_i a_i
       \right|\,\right|\, \mathcal{G}_N\right]\quad a.s.
    \end{equation}
\end{lemma}
With this Lemma in mind, we propose the following high-level assumption: let $\Prob_{\mathfrak{p}_N}$ denote the joint law of the population $\Prob_{(Y,Z)}$ and the design $\mathfrak{p}_N$ as described in Section \ref{sec:framework} (design part of this joint law, as before and in the original paper, is denoted as $\mathfrak{p}_N$). Let $\mathcal{A}_N = \sigma(Y^{(N)},Z^{(N)})$, and let $\E_{\mathfrak{p}_N}$ denote expectations over design variables only under $\mathfrak{p}_N$, conditional on $\mathcal{A}_N$. We formulate the following definition in terms of any design $\mathfrak{r}_N$, which might not necessarily coincide with the actual design $\mathfrak{p}_N$. 
\begin{definition}\label{def:rcc}
    A measurable $C_N\equiv C_N(Z^{(N)})\ge 0$ is a Rademacher domination
    coefficient of a design $\mathfrak{r}_N$ if for any countable family
    $A = \{(a_1(f),\dots,a_N(f)): f\in\mathcal{F}\}$ of
    $\mathcal{A}_N$-measurable random vectors,
    \begin{equation}\label{eq:rcc}
             \E_{\mathfrak{r}_N}\sup_{a\in A}\left|\sum_{i=1}^N
     \left(\frac{\xi_i}{\pi_i} - 1\right) a_i\right|\le C_N\;
     \E_{\varepsilon}\sup_{a\in A}\left|\sum_{i=1}^N \varepsilon_i a_i
     \right|\quad a.s.,
    \end{equation}
    where $\pi_i = \E_{\mathfrak{p}_N}\xi_i$ are the inclusion
    probabilities of the actual design $\mathfrak{p}_N$.
\end{definition}
The following lemma is a direct consequence of \Cref{lem:bern_bound}: 

\begin{lemma}\label{lem:suff}
    Let $\mathfrak{r}_N$ be a design, $\pi^{\mathfrak{r}_N}_i=\E_{\mathfrak{r}_N}\xi_i$, and suppose that
under $\mathfrak{r}_N$ the vector $(\xi_i/\pi_i)_i$ is subgaussian conditional on
$Z^{(N)}$ with parameter $B_N$.
\begin{sublemma}
\item \label{lemma:transfer_simple} $\mathfrak{r}_N$ has Rademacher domination coefficient
$C_1B_N+C_2\pi_0^{-1}+\sqrt3\,\|(\pi^{\mathfrak{r}_N}-\pi)/\pi\|_2$. For the actual
design $\mathfrak{p}_N$ the last term is zero.
\item \label{lemma:kl_transfer} If $d_N=D_{KL}(\mathfrak{p}_N(\cdot,Z^{(N)})\,\|\,\mathfrak{r}_N(\cdot,Z^{(N)}))$, the
actual design has Rademacher domination coefficient
$C(\pi_0^{-1}+B_N)\sqrt{d_N+\log2}$ for an absolute constant $C$.
\end{sublemma}
\end{lemma}

The key observation is that \Cref{eq:rcc} is the only additional condition needed to establish uniform limit theorems, as shown in the following proposition
\begin{proposition}\label{prop:growth_actual}
Let the actual design $\mathfrak{p}_N$ have Rademacher domination coefficient $C_N$.
\begin{subproposition}
\item \label{prop:growth_GC_actual} If $C_N=o_{\Prob}(\sqrt N)$, then $\|\Prob_N^\pi-P\|_{\mathcal{F}}=o_{\Prob}(1)$
for every $P$-Glivenko--Cantelli class with integrable envelope.
\item \label{prop:growth_donsker_actual} If $C_N=O_{\Prob}(1)$, $\mathcal{F}$ is $P$-Donsker, $\sup_f|Pf|<\infty$, and
$\G_N^\pi$ converges finite-dimensionally to a Gaussian process $\G^\pi$,
then $\G^\pi$ has a tight version and $\G_N^\pi\weakto\G^\pi$ in
$\ell^\infty(\mathcal{F})$.
\end{subproposition}
\end{proposition}

Thus, the problem is now to control the domination coefficient. The simplest case is covered by \Cref{lemma:transfer_simple} when the original design $\mathfrak{p}_N$ coincides with the reference design $\mathfrak{r}_N$ and is conditionally subgaussian with its $B_N$ satisfying appropriate growth condition. \Cref{lemma:kl_transfer} shows that we can instead require the same growth conditions for subgaussian parameter under $\mathfrak{r}_N$ with $d_N \equiv D_{KL}(\mathfrak{p}_N(\cdot,Z^{(N)})\,\|\,\mathfrak{r}_N(\cdot,Z^{(N)})) =  O_{\Prob}(1)$; alternatively, $d_N$ is allowed to grow if $B_N$ grows sufficiently slowly, e.g. Glivenko-Cantelli theorem will hold when the reference is uniformly conditionally subgaussian and $d_N = o_{\Prob}(N)$. A different approach is to generalize the first case of bounded KL-divergence:

\begin{corollary}\label{cor:ctg}
Let $\Prob_{\mathfrak{p}_N}\triangleleft\Prob_{\mathfrak{r}_N}$ and let the
reference $\mathfrak{r}_N$ have domination coefficient $C_N$. Then  conclusions of \Cref{prop:growth_actual} hold for the actual design, with
finite-dimensional convergence in \Cref{prop:growth_donsker_actual} required under the actual design.
\end{corollary}

\begin{proposition}\label{prop:ctgsuff}
Each of the following implies $\Prob_{\mathfrak{p}_N}\triangleleft\Prob_{\mathfrak{r}_N}$.
\begin{subproposition}
\item \label{prop:ctg_kl} $D_{KL}(\mathfrak{p}_N(\cdot,Z^{(N)})\,\|\,\mathfrak{r}_N(\cdot,Z^{(N)}))=O_{\Prob}(1)$.

\item \label{prop:ctg_renyi} For any $\epsilon> 0$, $\lim\limits_{\alpha \to 0+}\limsup\limits_{N\to\infty}\Prob(D_{\alpha}(\mathfrak{r}_N(\cdot,Z^{(N)})\,\|\,\mathfrak{p}_N(\cdot,Z^{(N)}))>\epsilon) = 0$, where $D_{\alpha}$ is the Rényi divergence of order $\alpha$.
\end{subproposition}
\end{proposition}
\begin{remark}
    Condition in \Cref{prop:ctg_renyi} is in fact also necessary for contiguity, see \citet[Theorem III.10.1]{shiryaev2016probability} and the proof of \Cref{prop:ctgsuff} in \Cref{app:hw_prop}.  Alternative set of necessary and sufficient conditions for contiguity can be found in \citet{liptser1982necessary}.
\end{remark}
\begin{remark}
    Using properties of the Rényi divergence and various inequalities relating divergences, \Cref{prop:ctg_renyi} and \Cref{prop:ctg_kl} can be replaced by conditions formulated in terms of divergences which are easier to work with in a particular application, e.g. total variation or $\chi^2$.  
\end{remark}

\begin{remark}\label{rem:}

 Let $J$  consist of the first $m=\lfloor N/2\rfloor$ labels of a permutation of $[N]$ generated independently from everything else and $I$ be the next label. In this remark $\E_{\mathfrak{p}}$ denotes expectation over both design variables and that random permutation, conditional on $\mathcal{A}_N$. Following \citet[Definition 1.1]{han2026correctionscomplexsamplingdesigns}, put
\[
 q_{I,J}=\E_{\mathfrak{p}}[\xi_I\mid I,J,\xi_J],\qquad v_N^2=\E_{\mathfrak{p}}[(q_{I,J}-\pi_I)^2].
\]
The proof of Han's Proposition~1.3, gives the admissible domination coefficient $2\pi_0^{-1}(1+\sqrt{ N}v_N)$. His Theorem~1.2 uses $v_N=o_{\Prob}(1)$ for the Glivenko--Cantelli conclusion and $\sqrt {N}v_N=O_{\Prob}(1)$ for the Donsker conclusion. In Section~1.6 they state without proof that $u_N$ can replace $v_N$ in both conditions, where
\[
 u_N^2=\sup_c\frac{\E_{\mathfrak{p}}[(\E_{\mathfrak{p}}[\xi_I\mid I,J,C]-\pi_I)^2]}{\E_{\mathfrak{p}}|C|},
 \qquad C=c_J(\xi_J).
\]
Each $c_J$ is measurable with finite prefix-free image consisting of nonempty binary words, and $|C|$ is the corresponding bit length.  For matched pairs design \Cref{ass:subg} is satisfied as shown in the following section, so original uniform limit theorems of HW21 are applicable. Calculations similar to those from Section 3.3 of \citet{han2026correctionscomplexsamplingdesigns} imply $(q_{I,J} - \pi_I)^2 = 0.25 \mathbf{1}_{I^* \in J}$ where $I^*$ is $I$'s pair, so $v_N^2 = 0.125 N/(N-1) \to 0.125$ and hence $\sqrt{N}v_N \to\infty$; $u_N$ based approach is applicable, though. Contiguity based approach of \Cref{cor:ctg} is, however, strictly more general even compared to $u_N$: it is possible to modify the example of \citet{han2026correctionscomplexsamplingdesigns} to get $\sqrt{N}u_N\to\infty$ yet there is a contiguous reference design with $C_N = O_{\Prob}(1)$ \footnote{Modify footnote~2 of \citet{han2026correctionscomplexsamplingdesigns}. Let $N=2m$, fix an $m$-set $H$, and let $\mathfrak r_N$ be uniform on all $m$-sets. Put $\mathfrak p_N=(1-\epsilon_N)\mathfrak r_N+\epsilon_N(\delta_H+\delta_{H^c})/2$ with $\epsilon_N=N^{-1/2}$. Both designs have $\pi_i=1/2$. The reference $\mathfrak r_N$ satisfies \Cref{ass:subg} by \Cref{ex:strat_sampling,prop:neg_ass}, and $\Vert \mathfrak p_N-\mathfrak r_N\Vert_{TV}\le \epsilon_N$ so \Cref{cor:ctg} applies. For the sample $S$, take the code $C=\mathbf1\{S\cap J=H\cap J\}$. Under the reference probability of a ``match" is $P_{\mathfrak{r}_N}(C=1|J) \le 2^m/\binom Nm\le(N+1)2^{-m}=o(\epsilon_N)$. Hence under the mixture, uniformly in $I,J$, by Bayes rule $\Prob_{\mathfrak{p}_N}(S=H\mid I,J,C=1)\ge0.5\epsilon_N/(0.5\epsilon_N+o(\epsilon_N))\to1$. On a match the conditional mean of $\xi_I$ is therefore $\mathbf1_{\{I \in H\}}+o(1)$. The code uses one bit and $\Prob_{\mathfrak{p}_N}(C=1)\ge\epsilon_N/2$, so $Nu_N^2\ge(1/8+o(1))N\epsilon_N\to\infty$. }
\end{remark}
\Cref{prop:ctgsuff} and \Cref{prop:growth_actual} show that it suffices to analyze a design which is sufficiently close to the original one in certain sense. This could be convenient when the actual design is difficult to analyze directly, but its properties are similar asymptotically to some other, simple design. One example is high-entropy designs: they converge to the rejective sampling design in terms of KL-divergence (in the sense that $d_N = o_{\Prob}(1)$), and rejective sampling design satisfies uniform subgaussianity condition as shown in the next section.\\
\\
Next, we suggest a method to prove finite-dimensional convergence of $\G^{\pi}_N$ and find its asymptotic covariance kernel. We note that the original results, Proposition 3.4 in HW21, is not valid as stated, and the expression for the covariance kernel stated there is correct if one assumes $Y^{(N)}$ is independent of $Z^{(N)}$; a counterexample is provided in \Cref{app:prop34_counterexample}. It's possible to correct their result, but instead we suggest a slightly different approach.
Our method differs from its HW analogue in that we require design-based CLT for the class ${\mu_f, f \in \mathcal{F}}$ instead of the original class and a different type of LLN for second-order inclusion probabilities. We put no bounds on second-order inclusion probabilities. As a consequence of the latter, our theorem applies to highly stratified designs like matched pairs.   Our design-based CLT assumption is formulated in terms of weak convergence in probability, but it could as well be formulated via weak convergence almost surely, as in HW21; see \citet[Section 1.13]{van2023weak} for details.

\begin{theorem}\label{th:findim}
Let \Cref{ass:bound_zero} hold, let $\mathcal{H}\subseteq L_2(P)$ be a
linear space, and let $K_1,K_2$ be symmetric bilinear forms on
$\mathcal{H}$. Write
$D_N(f)=N^{-1/2}\sum_i(\frac{\xi_i}{\pi_i}-1)\mu_{f}(Z_i), \sigma_{f,g}(Z) = \mathrm{cov}(f(Y),g(Y)|Z)$ and assume that
for every $f\in\mathcal{H}$:
\begin{enumerate}[label=(\roman*)]
\item \label{findim_conv} $D_N(f)\weakto \mathcal{N}(0,K_2(f,f))$ conditionally on $Z^{(N)}$, in
probability;
\item \label{findim_lln} $N^{-1}\sum_i(\xi_i^2/\pi_i^2-1)\,\sigma_{f,f}(Z_i)\to K_1(f,f)$
in probability.
\end{enumerate}
Then for every $f_1,\dots,f_k\in\mathcal{H}$,
$(\G_N^\pi f_j)_{j\le k}\weakto \mathcal{N}_k(0,(V(f_j,f_l))_{j,l\le k})$ with
\[
V(f,g)=P(fg)-Pf\,Pg+K_1(f,g)+K_2(f,g).
\]
In particular, if $\mathcal{F}\subseteq\mathcal{H}$, then $\G_N^\pi$ converges in finite-dimensional distributions to a centered Gaussian process indexed by $\mathcal{F}$ with covariance kernel $V$.
\end{theorem}

\begin{remark}
    Our formulation does not require the design-based variance of $D_N$,
    \[
s_N^2(f)=\V_{\mathfrak{p}}D_N(f) = \frac{1}{N}\sum_{1\le i,j\le N}^N \frac{\pi_{ij} - \pi_i \pi_j}{\pi_i \pi_j} \mu_f(Z_i)\mu_f(Z_j),
\]
to converge. However, it can be shown that if (i) holds for $f$ and
$\E[|D_N(f)|^{2+\delta}\mid Z^{(N)}]=O_{\Prob}(1)$\footnote{If design vector is conditionally subgaussian with subgaussian parameter $B_N = O_{\Prob}(1)$, the latter is satisfied. } for some $\delta>0$,
then $s_N^2(f)\to K_2(f,f)$ in probability. Conversely, if $s_N^2{f}\to K_2(f,f)$ in probability and either the limit is degenerate, i.e. $K_2(f,f) = 0$, or $D_N(f)/s_N(f)\weakto \mathcal{N}(0,1)$ conditionally on $Z^{(N)}$, in probability, then condition (i) of \Cref{th:findim} holds for $f$. 
\end{remark}
\begin{remark}\label{rem:asymp_balance}
    An important special case of \Cref{th:findim} is when $K_2 \equiv 0$, in which case \ref{findim_conv} is equivalent to
    \[
    \frac{1}{N}\sum_{i=1}^N \frac{\xi_i}{\pi_i}\mu_f(Z_i) -  \frac{1}{N}\sum_{i=1}^N \mu_f(Z_i) = o_{\Prob}(N^{-1/2}), \quad \forall f\in \mathcal{H},
    \]
    i.e. the error between HT estimator of $\mu_f$ and the usual estimator where the entire sample is available should be of order smaller than $N^{-1/2}$. This case of \textit{asymptotic balance} will hold when $\V_{\mathfrak{p}}D_N(f) = o_{\Prob}(1)$ for all $f$. In case of highly stratified designs (see \Cref{ex:strat_sampling}) with $k$ units per strata this condition will be satisfied if $\mu_f$ is Lipschitz and under $N^{-1}\sum_{j=1}^{N/k}\max_{1\le i \le i' \le k}\Vert Z_{\lambda_j^i} - Z_{\lambda_{j}^{i'}}\Vert_2 = o_{\Prob}(1)$; the latter condition is often made in the literature, see  \citet{cytrynbaum2021optimal, bai2026efficiency}.
\end{remark}

A difficulty one may encounter while applying \Cref{cor:ctg} is deriving the finite-dimensional convergence under the actual design. Contiguity transfers convergence in probability, so conditions that are of this form can be verified under the reference: this is the case for condition (ii) of \Cref{th:findim}, and for condition (i) in the context of  \Cref{rem:asymp_balance}, i.e. when $D_N(f)=o_{\Prob_{\mathfrak{r}_N}}(1)$. In that case the limit under the actual design coincides with the limit under the reference. When the design term does not vanish, its limit under $\mathfrak{p}_N$ can be obtained from Le Cam's third lemma (see e.g. \citet{vaart2000asymptotic}) applied to the pair formed by $D_N(f)$ and the design likelihood ratio $\mathfrak{p}_N/\mathfrak{r}_N$ under the reference. If $\mathfrak{p}_N$ is $\mathfrak{r}_N$ conditioned on an acceptance event, as in rerandomization designs \citep{li2018asymptotic}, the limit of the design term is its limit under the reference conditioned on that event and is not Gaussian in general. Finally, if $\text{TV}(\mathfrak{p}_N, \mathfrak{r}_N)\equiv \text{TV}(\mathfrak{p}_N(\cdot,Z^{(N)}),\mathfrak{r}_N(\cdot,Z^{(N)}))=o_{\Prob}(1)$, finite-dimensional limits coincides because TV distance metrizes weak convergence and $\text{TV}(\Prob_{\mathfrak{p}_N},\Prob_{\mathfrak{r}_N}) = \E \text{TV}(\mathfrak{p}_N, \mathfrak{r}_N)\to0$, while $\Prob_{\mathfrak{p}_N} \triangleleft \Prob_{\mathfrak{r}_N}$ due to \Cref{prop:ctg_kl}

\section{Examples}\label{sec:examples}

    We now verify that \Cref{ass:subg} is satisfied when $\xi^{(N)}$ is negatively associated (\citet{joag1983negative}), which includes almost all of the examples from \citet{han2021complex} except for high entropy designs that are covered by \Cref{cor:ctg}. For all but the latter example, we only verify that \Cref{prop:hw_prop_correct} is applicable, and the limit theorems follow from the results in HW21. For the high entropy designs, we both verify that our uniform limit theorems are applicable as well as finite-dimensional convergence result \Cref{th:findim}.\\ 
\\
The notion of negative association generalizes independence in a way that preserves the properties used to derive concentration inequalities; see \citet{wajc2017negative} for details. We begin with a definition:
\begin{definition}
    A collection $X_1,\dots, X_n$ of real-valued random variables is called negatively associated if for any pair of disjoint subsets $A_1$ and $A_2$ of $[N]$
    \[
    \mathrm{cov}(f(X_i)_{i\in A_1}, g(X_j)_{j\in A_2}) \le 0,
    \]
    for any real-valued measurable $f,g$ that are both weakly increasing in each argument and such that the covariance exists.
\end{definition}
\begin{remark}\label{remark:neg_ass}
    The pair of functions $f,g$ from the definition can also both be weakly decreasing because $\text{cov}(-f(X_i)_{i\in A_1}, -g(X_j)_{j\in A_2}) = \text{cov}(f(X_i)_{i\in A_1}, g(X_j)_{j\in A_2})$. 
\end{remark} 
\begin{proposition}\label{prop:neg_ass}
    Assume $\xi_1,\dots,\xi_N$ satisfy \Cref{ass:bound_zero} and are negatively associated conditional on $Z^{(N)}$. Then \Cref{ass:subg} is satisfied with $B = (\sqrt{2}\pi_0)^{-1}$.
\end{proposition}
\begin{example}[Stratified sampling, Examples 2.1 \& 2.4 from HW21]\label{ex:strat_sampling}
    Consider a stratified sampling design. Let $k$ and $\ell$ be the total number of units  and the number of sampled units within each block. Assume $N/k \in \mathbb{N}$. The population is partitioned into $N/k$ blocks 
    \[
    \{(\lambda_j^1,\dots,\lambda_j^k)\}_{j=1}^{N/k} \quad \text{s.t.}\quad 
	\bigsqcup_{j,s}\{\lambda_j^s\} = [N],\quad
 \lambda_j^s \in [N],
    \]    
    using a measurable function of $Z^{(N)}$, and $(\xi_{\lambda_j^1},\dots,\xi_{\lambda_j^k})_{j=1}^{N/k}$ are i.i.d. uniform on $\texttt{Slice}(k,\ell) = \{(x_1,\dots,x_k)\in\{0,1\}^{k}: \sum_i x_i = \ell\}$ and independent of $Y^{(N)}$, both conditional on $Z^{(n)}$. The special case $k=N$ corresponds to simple random sampling without replacement. Fixed $k$ includes highly stratified designs, such as matched pairs with $k=2$ and $\ell=1$ \citep{bai2026efficiency}. Fixed $N/k$ gives a bounded number of equal-sized strata, i.e. the ``coarsely" stratified sampling as in HW21. Assumption of equally sized strata could be weakened.
    
    Conditional on $Z^{(N)}$, $(\xi_{\lambda_j^1},\dots,\xi_{\lambda_j^k})$ are negatively associated for each $j$ by Lemma 8 from \citet{wajc2017negative}, and by Lemma 9 from the same source $\{(\xi_{\lambda_j^1},\dots,\xi_{\lambda_j^k})\}_{j=1}^{N/k}$, a union of $N/k$ independent sets of negatively associated variables, is also negatively associated.
\end{example}

\begin{example}[Bernoulli sampling,  Example 2.2 from HW21]
    Assume that, conditionally on $Z^{(N)}$, $\xi_i \sim Bernoulli(\pi_i)$  for some $\pi_i = \pi_i(Z^{(N)})$ and the variables are independent across $i$. Then $\xi^{(N)}$ are i.n.i.d. and hence negatively associated.
\end{example}
\begin{example}[Rejective sampling and high entropy designs,  Example 2.3 from HW21]\label{ex:rej_high_entropy}
    Consider a rejective sampling scheme; see, e.g., \citet{bertail2016sharp}. Let $k$ be the number of sampled units, and let the targeted first-order inclusion probabilities be $(\pi_1,\dots,\pi_N)$, with $\sum_i \pi_i = n$. Then the probability of any allocation $\xi \in \texttt{Slice}(N,k)$, conditional on $Z^{(N)}$, is
    \[
    R_k(\xi) = \frac{1}{C} \prod_{i=1}^N p_i^{\xi_i} (1-p_i)^{1-\xi_i},
    \]
    where $C$ is the normalization constant and the vector of parameters $p = (p_1,\dots,p_N)$ is such that $(\pi_1,\dots,\pi_N)$ are the first-order inclusion probabilities and $\sum_i p_i = n$. The indicators are distributed as Bernoulli variables drawn independently and then conditioned on their sum. Assume \Cref{ass:bound_zero} holds. Then the arguments in the proof of Theorem 3(i) in \citet{bertail2016sharp} establish that the design variables are conditionally negatively associated.\\
    \\
    In general, high entropy designs, e.g. any design $\mathfrak{p}_N$ which has the same first-order inclusion probabilities as the rejective sampling design $\mathfrak{r}_N$ and satisfies $d_N = D_{KL}(\mathfrak{p}_N(\cdot, Z^{(N)})\Vert \mathfrak{r}_N(\cdot, Z^{(N)})) = o_{\Prob}(1)$, are not uniformly subgaussian, i.e. they do not satisfy \Cref{ass:subg}; see \citet{han2026correctionscomplexsamplingdesigns}. However, it has just been shown that $\xi^{(N)}$ under $\mathfrak{r}_N$ are conditionally negatively associated and hence conditionally uniformly subgaussian, so \Cref{cor:ctg} applies.\\
    \\
    To find the finite-dimensional limit, we note that it suffices to find the limit under rejective sampling since by Pinsker's inequality $\text{TV}^2(\mathfrak{p}_N, \mathfrak{r}_N)\le d_N/2 = o_{\Prob}(1)$ and hence $\text{TV}(\Prob_{\mathfrak{p}_N},\Prob_{\mathfrak{r}_N}) \to 0$ as in Section 4. First, assume there is a measurable function $e:\mathcal{Z}\to [0,1]$ such that 
    \[
    N^{-1}\sum_{i=1}^N |\pi_i - e(Z)| = o_{\Prob}(1), \quad \E[e(Z)(1-e(Z))] > 0.
    \]
Then it can be shown that \Cref{th:findim} applies with $\mathcal{H}=L_2(P)$ and
    \begin{flalign*}
        K_1(f,g) &= \E\left[\frac{1-e(Z)}{e(Z)}\sigma_{f,g}(Z)\right],\\
    K_2(f,g) &= \E\left[\frac{1-e(Z)}{e(Z)}\mu_f(Z)\mu_g(Z)\right] - \frac{\E\left[{1-e(Z)}\mu_f(Z)\right]\E\left[{(1-e(Z))}\mu_g(Z)\right]}{\E[e(Z)(1-e(Z))]},
    \end{flalign*}
    so that the covariance is 
    \[
    V(f,g) = \E\left[\frac{f(Y)g(Y)}{e(Z)}\right] - PfPg - \frac{\E\left[{1-e(Z)}\mu_f(Z)\right]\E\left[{(1-e(Z))}\mu_g(Z)\right]}{\E[e(Z)(1-e(Z))]}.
    \]
    In particular, when $Y^{(N)}$ is independent of $Z^{(N)}$, $\mu_f = Pf$ a.s. and the covariance reduces to
    \[
    V(f,g) = A Pfg - \left(1 + \frac{(1-\lambda)^2}{\E e(Z)(1-e(Z))}\right)PfPg,
    \]
    where $A = \E [1/e(Z)]$ and $\lambda = \E e(Z)$, coinciding with the expression from HW21. See \Cref{app:examples} for details.
\end{example}

\begin{example}[Stratified sampling with overlap, Example 2.5 from HW21]\label{ex:overlap}
    Consider the design from \citet{saegusa2019large}: there are $k$ potentially overlapping data sources $\{U_{N_1},\dots,U_{N_k}\} \subset U_N, \cup_{\ell=1}^k U_{N_{\ell}} = U_N$, which can in principle depend on $Z^{(N)}$; $k$ is a deterministic parameter. Then we draw samples $s_{\ell}$ of size $n_{\ell}$ from source $U_{N_{\ell}}$ by sampling without replacement, independently across sources. The final sample is then $s = \cup_{\ell} s_{\ell}$.\\
    \\
    Let $\bar{\pi}_i^{\ell} = n_{\ell}/N_{\ell}$, and let $\bar{\xi}_i^{\ell} \in \{0,1\}$ be an indicator of whether unit $i$ is sampled in $U_{N_{\ell}}$. Assume $\bar{\pi}_i^{\ell} \ge \pi_0 > 0$. Then the Hartley measure $\Prob^{\pi}_N$ is defined as
    \[
    \Prob^{\pi}_Nf \equiv \frac{1}{N}\sum_{i=1}^N\sum_{\ell = 1}^k \frac{\bar{\xi}_i^{\ell}\rho_i^{\ell}}{\bar{\pi}_i^{\ell}}f(Y_i), 
    \]
    where $\rho_i^{\ell} \equiv \rho_i^{\ell}(Z^{(N)}) \in [0,1]$ and $\sum_{\ell=1}^k \rho_i^{\ell} = 1$ if $i \in U_{N_{\ell}}$ and $\rho_i^{\ell} = 0$ otherwise. To map this setup into our framework, set
    \[
    \pi_i \equiv \prod_{\ell = 1}^k\bar{\pi}_i^{\ell},\quad 
    \xi_i \equiv \sum_{\ell=1}^k \bar{\xi}_i^{\ell}\rho_i^{\ell} \prod_{\ell' \neq \ell}\bar{\pi}_i^{\ell'},
    \]
    so that $\G^{\pi}_N = \sqrt{N}(\Prob_N^{\pi} - P)$ coincides with the Horvitz-Thompson process defined in \ref{eq:ht_def}. This design also satisfies \Cref{ass:bound_zero}; see HW21. Finally, note that
    \[
    \frac{\xi_i}{\pi_i} - 1 = \sum_{\ell = 1}^k \rho^{\ell}_i \left(\frac{\bar{\xi}_i^{\ell}}{\bar{\pi}_i^{\ell}} - 1\right).
    \]
    Conditional on $Z^{(N)}$, for each $\ell$, the procedure is sampling without replacement. Hence, by \Cref{ex:strat_sampling} and \Cref{prop:neg_ass}
 \begin{equation}\label{eq:strat_overlap_neg_ass}
              \E \left[\left.\exp\left(\lambda \sum_{i\in U_{N_{\ell}}} \left(\frac{\bar{\xi}_i^{\ell}}{\bar{\pi}_i^{\ell}} - 1\right) a_i\right)\right| Z^{(N)}\right] \le \exp\left(\frac{\lambda^2\Vert a \Vert_2^2}{4\pi_0^2}\right),\quad \forall a\in\mathbb{R}^N, \lambda \ge 0\quad a.s.
 \end{equation}
    Because sampling is independent across sources conditional on $Z^{(N)}$, we obtain
   \begin{flalign*}
        \E \left[\left.\exp\left(\lambda \sum_{i=1}^N \left(\frac{\xi_i}{\pi_i} - 1\right) a_i\right)\right| Z^{(N)}\right] 
        &= \E \left[\left.\exp\left(\lambda \sum_{\ell=1}^k\sum_{i=1}^N \left(\frac{\bar{\xi}_i^{\ell}}{\bar{\pi}_i^{\ell}} - 1\right) \rho_{i}^{\ell}a_i\right)\right| Z^{(N)}\right]\\
        &= \prod_{\ell=1}^k   \E \left[\left.\exp\left(\lambda \sum_{i=1}^N \left(\frac{\bar{\xi}_i^{\ell}}{\bar{\pi}_i^{\ell}} - 1\right) \rho_{i}^{\ell}a_i\right)\right| Z^{(N)}\right]\\
        &\le \prod_{\ell=1}^k \exp\left(\frac{\lambda^2\Vert a \Vert_2^2}{4\pi_0^2}\right)\\
        &=\exp\left(\frac{\lambda^2k\Vert a \Vert_2^2}{4\pi_0^2}\right),
   \end{flalign*}
   where the inequality follows from \ref{eq:strat_overlap_neg_ass} and $\rho_{i}^{\ell} \in [0,1]$. Thus, \Cref{ass:subg} is satisfied with $B_N = \sqrt{k}(\sqrt{2}\pi_0)^{-1}$.
\end{example}

\begin{example}[Gram–Schmidt walk]\label{ex:gsw}
    Consider the Gram–Schmidt walk (GSW) design proposed in \citet{bansal2018gram}, focusing on kernelized GSW as discussed in \citet{harshaw2021algorithmic,cytrynbaum2026limits}. In this example, the interpretation of $\xi^{(N)}$ is treatment allocation rather than sample selection. Following the notation in the literature, we explain the design with $\xi \in \{-1,1\}$ instead of $\{0,1\}$ and then map the results into our setup.\\
    The GSW algorithm takes as input an $N\times N$ positive semidefinite matrix $\Gamma_N$  with diagonal entries at most one. It starts with an infeasible fractional allocation ${}_0\xi^{(N)} = ({}_0\xi_1, \dots, {}_0\xi_N) = 0 \in [-1,1]^N$. At each step $t \ge 1$, it selects an index $p_t$, which it keeps until ${}_t\xi_{p_t}$ reaches either $-1$ or $1$, and selects an update direction $u$ as a solution to 
    \[
    \min_{u\in\mathbb{R}^N}  u'\Gamma_N u\quad \text{s.t.}\quad u_{p_t} = 1,\ u_j = 0, \forall j \in \mathcal{A}_t,
    \]
     where $\mathcal{A}_t = \{i: {}_t\xi_i \in \{-1,1\}\}$. Then a step size $\delta_t$ is randomly selected between the largest positive and smallest negative step sizes such that $\xi_t + \delta_t u_t \in [-1,1]^N$ and the updates have mean zero. It can be shown that such a procedure terminates in a finite number of steps with an allocation in $\{-1,1\}^N$; see \citet{harshaw2021algorithmic,harshaw2024balancing} for details. Kernelized GSW is a special case with  $\Gamma_N = \phi I_N + 0.5(1-\phi)K_N$ where $K_N = (K(Z_i,Z_j))_{(i,j)\in [n]^2}$ for some kernel $K$ with $K(Z_i,Z_j)\le 2$ and a robustness parameter $\phi \in (0,1)$.   
    It has been shown by \citet{cytrynbaum2026limits} that GSW enjoys certain optimality properties in the context of estimating the average treatment effect when the outcome model $m(Z) = \E[Y_i(1) + Y_i(0)|Z]$ is in a space of smooth functions.\\
    \\
    Let $\bar{\xi}^{(N)} \equiv (\xi^{(N)} + 1)/2$. Then $\bar{\xi}^{(N)} \in [0,1]^{N}$ and $\xi_i = \frac{\bar{\xi}_i}{0.5} - 1 \equiv \frac{\bar{\xi}_i}{\pi_i} - 1$. Because $Y^{(N)}$ is not used to compute $\xi^{(N)}$ and hence $\bar{\xi}^{(N)}$, conditional independence holds. Using results from \citet{harshaw2024balancing}, it's possible to show that $\bar{\xi}^{(N)}$ is conditionally subgaussian; see \Cref{app:examples} for details.

\end{example}
\section{Conclusion}\label{sec:conclusion}
We demonstrate that the global uniform limit theorems from \citet{han2021complex} are not valid under the assumptions stated therein by providing a counterexample. We demonstrate that the reason is the failure of a maximal inequality which bounds the complexity of the Horvitz-Thompson process by the complexity of the usual empirical process. We provide a sufficient condition which allows us to restore the inequality and hence the limit theorems. Refinements of that condition are suggested which apply to more general class of designs. We verify that the proposed conditions are satisfied in a number of designs from the literature. Finally, we also prove a finite-dimensional convergence result for Horvitz-Thompson process and obtain a covariance formula that accounts for the dependence between outcomes and covariates.\\
\\
\textbf{AI Use Acknowledgment}: ChatGPT 6.1 and 6.2 Sol assisted in constructing proofs, finding counterexamples, and doing literature searches. All results were checked by the author, who takes full responsibility for the content.

\bibliographystyle{ecta}
\singlespacing
\bibliography{ref}

\onehalfspacing
\frenchspacing
\newpage
\appendix
\appendixpage

\section{Counterexample with non-degenerate conditional distribution of outcomes}\label{app:counterexample_non_degen}
We consider the same setup as in the main text but with $Y_i = Z_i J_i$, where $J_i \sim \mathcal{N}(1,1)$, independent across $i$ and of everything else. Then $S_N = \sum_i Y_i$ has zero mean and variance $2N$. Next,
\[
\sum_{i=1}^N \frac{\xi_i}{\pi_i} (f(Y_i) - Pf) = \sum_{i=1}^N (1+VZ_i)J_iZ_i = \sum_{i=1}^N Y_i + V \sum_{i=1}^N J_i \equiv S_N + V G_N,
\]
where $G_N \sim \mathcal{N}(N,N)$. Similarly, 
\[
\E (S_N + V G_N)^2 = 2N + \E G_N^2 = 3N+ N^2,
\]
so $C$ from \Cref{prop:hw_propc1} has to be larger than $\sqrt{(N+3)/8}$.
\section{Counterexample to \Cref{th:d_hw21}}\label{app:counterexample_donsker}
Let $U_i \sim i.i.d. U([0,1])$, set $Y_i = Z_i = U_i$, and set
\[
\mathcal{F} = \{\mathbf{1}_{(-\infty,t]}: t\in \{0\}\cup \{k^{-1}, k\in\N\}\}.
\]
This is a class of indicators of cells, hence a VC subgraph class with VC dimension 1. It has a square-integrable envelope $F = 1$, so $\mathcal{F}$ is $P$-Donsker. For $N \ge 4$, let
\[
m_N = \lfloor \sqrt{N} \rfloor,
\]
and let $R_{N,i}$ denote the rank of $U_i$ among $U_1,\dots,U_N$. Define signs $s_{N,r}$ as
\[
s_{N,r} = \begin{cases}
    +1, &r \in [1,m_N],\\
    -1, &r \in (m_N,2m_N],\\
    (-1)^{r+1}, &r \in (2m_N,N],
\end{cases}
\]
i.e. the first $m_N$ smallest observations get weight 1, the second $m_N$ smallest observations get $-1$, and the weights of the remaining ones alternate. Let $V$ be a Rademacher variable independent of everything else, and set
\[
\xi_{N,i} = \frac{1 + Vs_{N,R_{N,i}}}{2}.
\]
Similarly to the counterexample in the main text, it corresponds to a design where either all units with $s_{N,R_{N,i}} = 1$ get selected, or all units with $s_{N,R_{N,i}} = -1$ do, with equal probabilities. If $U_i = U_j$ for some $i,j$, break ties using the index, e.g. $R_{N,i} < R_{N,j}$ if $i < j$. Then the design $\mathfrak{p}$ is measurable as a function of $z^{(N)}$. Similarly, $\pi_{N,i} = 1/2$ and $Y^{(N)}$ is conditionally independent of $\xi^{(N)}$.\\
\\
Let 
\[
H_N(k) = \sum_{r=1}^k s_{N,r},
\]
so that, by the definition of $s_{N,r}$,
\[
H_N(k)= \begin{cases}
    k, &k \in [0,m_N],\\
    2m_N - k, &k \in (m_N,2m_N],\\
    \frac{(-1)^{k+1} + 1}{2}, &k \in (2m_N,N].
\end{cases}
\]
The value of $H_N(k)$ for $k > 2m_N$, in particular $H_N(N)$, can also be written as $k \mod 2$. With this notation, \Cref{ass:lln_treat} means
\[
\sum_{i=1}^N\left(\frac{\xi_{N,i}}{\pi_{N,i}} - 1\right) = V H_N(N) = o_{\Prob}(N),
\]
which is true because $V H_N(N) = O_{\Prob}(1)$. \Cref{ass:clt_treat} follows by a similar argument. Now let
\[
K_N(t) = \sum_{i=1}^N f_t(U_i) = \sum_{i=1}^N \mathbf{1}\{U_i \le t\} 
\]
and note that the observations $U_i$ below $t$ have ranks $1,\dots,K_N(t)$, which implies
\begin{flalign*}
    \G^{\pi}_Nf_t &= \frac{1}{\sqrt{N}}\sum_{i=1}^N \left((1+Vs_{N,R_{N,i}})\mathbf{1}\{U_i \le t\} - t\right) = 
\G_N f_t + \frac{V}{\sqrt{N}}\sum_{i=1}^N s_{N,R_{N,i}}\mathbf{1}\{U_i \le t\}\\
 &= \G_N f_t + \frac{V}{\sqrt{N}}\sum_{r=1}^{K_N(t)} s_{N,r} =  \G_N f_t + \frac{V}{\sqrt{N}}H_N(K_N(t)).
\end{flalign*}
For any fixed $t > 0$, $N^{-1}K_N(t) \overset{\Prob}{\to} t$ by the WLLN, and because $N^{-1}2m_N \to 0$,
\[
P(K_N(t) \ge 2m_N) = P\left(\frac{K_N(t)}{N} \ge \frac{2m_N}{N}\right) \to 1.
\]
On that event, $N^{-1/2}H_N(K_N(t)) \overset{\Prob}{\to} 0$ and hence $N^{-1/2}VH_N(K_N(t)) \overset{\Prob}{\to} 0$. If $t = 0$, then $K_N(0) = 0$ and $H_N(K_N(0)) = 0$, so convergence trivially holds. Thus, for any feasible $(t_1,\dots,t_k)$
\[
\left(\frac{V}{\sqrt{N}}H_N(K_N(t_1)),\dots,\frac{V}{\sqrt{N}}H_N(K_N(t_k))\right) \overset{\Prob}{\to} 0,
\]
which implies $\G^{\pi}_N$ converges finite-dimensionally to $\G$, the limit of $\G_N$, so all conditions of \Cref{th:d_hw21} hold.\\
\\
Let $t_N = 1/m_N$ so that $f_{t_N}\in\mathcal{F}$. Then $\E m_N^{-1}K_N(t_N) = N/m_N^2 \to 1$ and
\[
\V m_N^{-1}K_N(t_N) = \frac{N}{m_N^2}P(U_i \le m_N^{-1})(1 - P(U_i \le m_N^{-1})) = \frac{N(m_N - 1)}{m_N^4} \to 0,
\]
which implies $m_N^{-1}K_N(t_N) \overset{\Prob}{\to} 1$. Next, by the definition of $H_N$,
\[
\left|\frac{H_N(K_N(t_N)) - m_N}{m_N} \right| = \left|\frac{H_N(K_N(t_N)) - H_N(m_N)}{m_N} \right| \le \left|\frac{K_N(t_N) - m_N}{m_N} \right| = o_{\Prob}(1),
\]
 hence $N^{-1/2}H_N(K_N(t_N)) \overset{\Prob}{\to} 1$, so the $V$ term from the decomposition of $\G^{\pi}_N$ does not vanish asymptotically. In particular, because  $\E (\G_N f_{t_N})^2 = t_N(1-t_N) \to 0$, by Markov's inequality $\G_N f_{t_N} \overset{\Prob}{\to} 0$ and
\begin{equation}\label{eq:ht_drift_limit}
    \G_N^{\pi} f_{t_N} -V = \G_N f_{t_N} + \frac{V}{\sqrt{N}}H_N(K_N(t_N)) - V \overset{\Prob}{\to} 0. 
\end{equation}
Let $\rho(t,s) = (\V(\G f_t - \G f_s))^{1/2}$ be the intrinsic semimetric on the index set. Then $\rho(t_N, 0) = \sqrt{t_N(1-t_N)} \to 0$, so for any $\delta > 0$  \Cref{eq:ht_drift_limit} gives
\begin{flalign*}
    \limsup_{N}\Prob\left(\sup_{\rho(t,s) < \delta}|\G^{\pi}_Nf_t - \G^{\pi}_N f_s| > \frac{1}{2}\right) &\ge
\limsup_N \Prob\left(|\G^{\pi}_N f_{t_N} - \G^{\pi}_N f_0| > \frac{1}{2}\right)\\
&= \limsup_N \Prob\left(|V + o_{\Prob}(1)| > \frac{1}{2}\right) = 1.
\end{flalign*}
Thus, $\G^{\pi}_N$ is not $\rho$-stochastically equicontinuous, so $\G^{\pi}_N$ cannot converge to a tight limit in $\ell^{\infty}(\mathcal{F})$ (by contradiction, using Theorem 1.5.7 and Addendum 1.5.8 of \citet{van2023weak}).

\section{Counterexample to Proposition 3.4 from HW21}\label{app:prop34_counterexample}
Proposition 3.4 from HW21 is a result for proving finite-dimensional convergence of $\G^{\pi}_N$. We state the original proposition here for convenience. We recall that $\pi_{ij} = \E_{\mathfrak{p}} \xi_i \xi_j$ and 
\[
c_{ij}\equiv \frac{\pi_{ij} - \pi_i \pi_j}{\pi_i \pi_j} = \text{Cov}_{\mathfrak{p}}\left(\frac{\xi_i}{\pi_i}, \frac{\xi_j}{\pi_j}\right).
\]
\begin{proposition}[Proposition 3.4, HW21]
    Suppose \Cref{ass:bound_zero} and the following conditions hold:
    \begin{enumerate}[label=(\arabic*)]
\item There is $q\in[4,+\infty]$ such that for any i.i.d.\ random variables $V_i$ on the population space with $\Vert V_1 \Vert_{L_q(\Prob_{(Y,Z)})}<\infty$
\[
S_N^{-1}\bigl(N^{-1}\sum_{i=1}^N(\xi_i/\pi_i)V_i-N^{-1}\sum_{i=1}^NV_i\bigr)\weakto N(0,1)
\]
under the design for almost every $\omega \in \mathcal{X}$, where
$S_N^2=N^{-2}\sum_{1\le i,j \le N}c_{ij}V_iV_j$ is the design-based variance.
\item $N^{-1}\sum_{i=1}^Nc_{ii}\to\mu_{\pi1}$ in probability;
\item $\sup_N\sup_{i\ne j}N|\pi_{ij}-\pi_i\pi_j|\le K$ and
$N^{-1}\sum_{i\ne j}c_{ij}\to\mu_{\pi2}$ in probability.
\end{enumerate}
If $F$ is such that $\Vert F  \Vert_{L_q(\Prob_{(Y,Z)})}<\infty$ for $q$ that verifies (1), then $\G^{\pi}_N$ converges finite-dimensionally to a Gaussian process $\G^{\pi}$ with covariance kernel
\begin{equation}\label{eq:hwcov}
\mathrm{cov}(\G^\pi f,\G^\pi g)=P(fg)-Pf\,Pg+\mu_{\pi1}P(fg)+\mu_{\pi2}\,Pf\,Pg .
\end{equation}
\end{proposition}
The counterexample is as follows: let $\mathcal{F} = \{f\}, f(y) = y$, $Y_i = Z_i \sim \text{Bernoulli}(1/2)$, the design is Bernoulli with 
\[
\pi_i(Z^{(N)}) = \pi(Z_i) = \frac{3 - 2Z_i}{4}.
\]
Then $c_{ij} = 0$ if $i\neq j$ and $c_{ii} = \pi_i^{-1} - 1$, $\mu_{\pi1} = 5/3$ and $\mu_{\pi2} = 0$. Design-based CLT is satisfied by Lindeberg-Feller CLT, as argued in HW21, under \Cref{ass:bound_zero}. \Cref{eq:hwcov} thus yields 
\[
\V \G^{\pi}f = \V Y_i + \frac{5}{3}\E Y_i = \frac{13}{12},
\]
but 
\[
\G^{\pi}_Nf =\frac{1}{\sqrt{N}}\sum_{i=1}^N \left(\frac{\xi_i}{\pi_i}Y_i - \frac{1}{2}\right) 
\]
is a normalized sum of i.i.d. terms because $\xi_i$ are Bernoulli and $\pi_i$ depends only on $Y_i=Z_i$. $\G^{\pi}_Nf$ thus converges by standard univariate CLT, and $\V \G^{\pi}_Nf = \E Z_i/\pi(Z_i) - 1/4 = 7/4$.

\section{Proofs for Section \ref{sec:correction}}\label{app:hw_prop}

\begin{proof}
    To simplify notation, let $w_i = \xi_i/\pi_i$. 
    First, note that the process
    \[
    S_w = \sum_{i=1}^N w_i(f(Y_i) - Pf)
    \]
    can be decomposed into $S_w = R_w + D +D_w$, where
    \begin{flalign*}
    R_w(f) &= \sum_{i=1}^N w_i (f(Y_i) - \mu_f(Z_i)),\\
    D_w(f) &= \sum_{i=1}^N \left(w_i-1\right) (\mu_f(Z_i)-Pf),\\
    D(f) &= \sum_{i=1}^N (\mu_f(Z_i)-Pf),
\end{flalign*}
with $\mu_f(Z_i) = \E[f(Y_i)|Z_i]$.\\
\\
    \textit{Step 1}. Consider $R_w$. For any $\sigma(w^{(N)},Z^{(N)})$-measurable $J \subset [N]$, let
    \[
    R^J = \sum_{i \in J} (f(Y_i)-\mu_f(Z_i)),
    \]
    so that $\E [R|w^{(N)},Z^{(N)}, (Y_i)_{i\in J}] = R^J$ for $R \equiv R^{[N]} \equiv S - D$, and hence by \Cref{lem:sup_p_convexity} and conditional Jensen's inequality
    \[
     \sup_{f\in\mathcal{F}} |R^J(f) |^p  
     =\sup_{f\in\mathcal{F}} |\E [R(f)\mid w^{(N)},Z^{(N)}, (Y_i)_{i\in J}]|^p   \le \E [\sup_{f\in\mathcal{F}} |R(f)|^p \,\mid\,  w^{(N)},Z^{(N)}, (Y_i)_{i\in J}],
    \]
    which implies 
\begin{equation}\label{eq:Rw_subset_max_ineq}
        \E [   \sup_{f\in\mathcal{F}} |R^J(f)|^p \mid w^{(N)},Z^{(N)}] \le \E [\sup_{f\in\mathcal{F}}| R(f)|^p \mid  w^{(N)},Z^{(N)}].
\end{equation}
    Let $\pi$ be a permutation of $[N]$ such that $w_{(i)} = w_{\pi(i)}$ where $w_{(1)}\ge w_{(2)}\ge \dots \ge w_{(N+1)} \equiv 0$ are the reversed order statistics of $w^{(N)}$, and set $J_k = \{\pi(1),\dots,\pi(k)\}$. Set $d_i = w_{(i)} - w_{(i+1)}$. Then $w_{\pi(i)} = w_{(i)} = \sum_{k =i}^N d_k$ and
\begin{flalign*}
        R_w &= \sum_{i=1}^N w_{\pi(i)}(f(Y_{\pi(i)}) - \mu_f(Z_{\pi(i)})) = \sum_{i=1}^N \sum_{k=i}^N d_k (f(Y_{\pi(i)}) - \mu_f(Z_{\pi(i)}))\\ &= \sum_{k=1}^N d_k \sum_{i=1}^k  (f(Y_{\pi(i)}) - \mu_f(Z_{\pi(i)})) = \sum_{k=1}^N d_k R^{J_k}.
\end{flalign*}
Fix $w^{(N)},Z^{(N)}$, and assume $w_{(1)} = \sum_k d_k > 0$. Then $w_{(1)}^{-1}R_w = w_{(1)}^{-1}\sum_{k=1}^N d_k R^{J_k}$ is a convex combination of $\{R^{J_k}\}_k$, so
\begin{flalign*}
    \E [\sup_{f\in\mathcal{F}} |R_w|^p \mid  w^{(N)},Z^{(N)}] &= w_{(1)}^p\E \left[\left.\sup_{f\in\mathcal{F}} \left|w_{(1)}^{-1}\sum_k d_k R^{J_k} \right|^p \right|  w^{(N)},Z^{(N)}\right]\\ 
    &\le w_{(1)}^{p-1}\sum_kd_k \E \left[\left. \sup_{f\in\mathcal{F}}| R^{J_k} |^p\, \right|\, w^{(N)},Z^{(N)}\right]\\
&\le w_{(1)}^{p-1}\sum_kd_k \E \left[\left. \sup_{f\in\mathcal{F}}| R |^p\, \right|\, w^{(N)},Z^{(N)}\right]\\ 
&= w_{(1)}^p\E \left[\left. \sup_{f\in\mathcal{F}}| R |^p\, \right|\, w^{(N)},Z^{(N)}\right]\\
&\le \pi_0^{-p}\E \left[\left. \sup_{f\in\mathcal{F}}| R |^p\, \right|\, w^{(N)},Z^{(N)}\right],
\end{flalign*}
where the first inequality follows from \Cref{lem:sup_p_convexity}, the second follows from \ref{eq:Rw_subset_max_ineq}, and the last follows from $\xi_i \in [0,1]$ and $\pi_i \ge \pi_0$. If $w_{(1)} = 0$, then the same inequality is trivially satisfied. Thus, by integrating and taking $1/p$ powers, we get
\begin{equation}\label{eq:Rw_le_S-D}
    \Vert R_w \Vert_{p,\mathcal{F}} \le \pi_0^{-1}\Vert R \Vert_{p,\mathcal{F}} \equiv \pi_0^{-1} \Vert S-D \Vert_{p,\mathcal{F}}.
\end{equation}
\\
    \textit{Step 2}. Now consider $D_w$.
By \Cref{lem:bern_bound} and Jensen's inequality, we have
\begin{flalign*}
     \E\left[\left.\sup_{f\in\mathcal{F}}\left|\sum_i (w_i - 1) (\mu_f(Z_i)-Pf)\right|^p\, \right|\, Z^{(N)}\right]&\le L\;
\left(\E\left[\left.\sup_{f\in\mathcal{F}}\left|\sum_i \varepsilon_i (\mu_f(Z_i)-Pf)\,\right|\,\right|Z^{(N)}\right]\right)^p\\
&\le L \;
\E\left[\left.\sup_{f\in\mathcal{F}}\left|\sum_i \varepsilon_i (\mu_f(Z_i)-Pf)\right|^p\,\right|\,Z^{(N)}\right],
\end{flalign*}
where $L = (BC_1 \sqrt{p} + \pi_0^{-1}C_2)^p$. By integrating over $Z^{(N)}$, we obtain
\[
\Vert D_w\Vert_{p,\mathcal{F}} \le (BC_1 \sqrt{p} + \pi_0^{-1}C_2)\Vert \sum_i \varepsilon_i (\mu_f(Z_i)-Pf)\Vert_{p,\mathcal{F}}.
\]
Finally, desymmetrization (Lemma 2.3.6 from \citet{van2023weak}) gives 
\[
\left\Vert \sum_i \varepsilon_i (\mu_f(Z_i)-Pf)\right\Vert_{p,\mathcal{F}} \le 2 \left\Vert \sum_i (\mu_f(Z_i)-Pf)\right\Vert_{p,\mathcal{F}}\equiv 2 \left\Vert D\right\Vert_{p,\mathcal{F}},
\]
which implies 
\begin{equation}\label{eq:Dw_le_H}
    \Vert D_w\Vert_{p,\mathcal{F}} \le 2(BC_1 \sqrt{p} + \pi_0^{-1}C_2) \Vert D\Vert_{p,\mathcal{F}}.
\end{equation}
\textit{Step 3}. Since $D = \E [S\mid Z^{(N)}]$, by Jensen's inequality we  have
\[
\sup_{f\in\mathcal{F}}|D(f)|^p = \sup_{f\in\mathcal{F}} \left|\E [S\mid Z^{(N)}]\right|^p \le \E [\sup_{f\in\mathcal{F}} |S(f)|^p\mid Z^{(N)}],
\]
so $\Vert D\Vert_{p,\mathcal{F}}\le \Vert S\Vert_{p,\mathcal{F}}$, and by using \Cref{lem:sup_norm_triangle} together with \ref{eq:Rw_le_S-D} and \ref{eq:Dw_le_H} we get
\[
 \Vert S_w\Vert_{p,\mathcal{F}} \le  \Vert R_w\Vert_{p,\mathcal{F}} +  \Vert D\Vert_{p,\mathcal{F}} +  \Vert D_w\Vert_{p,\mathcal{F}} \le (2\pi_0^{-1} + 1 +2(BC_1 \sqrt{p} + \pi_0^{-1}C_2))\Vert S\Vert_{p,\mathcal{F}}.
\]
To get the constants from the statement of the proposition, note that $\sqrt{p}\ge1$.
\end{proof}

\begin{lemma}\label{lem:sup_norm_triangle}
    Assume $A$ and $B$ are random elements in $ \ell^{\infty}(\mathcal{F})$ and let $C_f = A_f + B_f$ for each $f\in\mathcal{F}$. Then
    \[
    \Vert C_f \Vert_{p,\mathcal{F}} \le \Vert A_f \Vert_{p,\mathcal{F}} + \Vert B_f \Vert_{p,\mathcal{F}}.
    \]
\end{lemma}
\begin{proof}
    Note that
\begin{flalign*}
    \sup_{f\in\mathcal{F}} |A_f + B_f|^p  = (\sup_{f\in\mathcal{F}} |A_f + B_f|)^p \le (\sup_{f\in\mathcal{F}} |A_f| + \sup_{f\in\mathcal{F}}|B_f|)^p,
\end{flalign*}
so Minkowski's inequality gives
\begin{flalign*}
    \Vert C_f \Vert_{p,\mathcal{F}} &= (\E \sup_{f\in\mathcal{F}} |A_f + B_f|^p)^{1/p} \le (\E (\sup_{f\in\mathcal{F}} |A_f| + \sup_{f\in\mathcal{F}}|B_f|)^p)^{1/p}\\ &\le   (\E \sup_{f\in\mathcal{F}} |A_f|^p)^{1/p} + (\E \sup_{f\in\mathcal{F}} |B_f|^p)^{1/p} =     \Vert A_{f} \Vert_{p,\mathcal{F}} +     \Vert B_f \Vert_{p,\mathcal{F}}.
\end{flalign*}
\end{proof}

\begin{proof}[\Cref{lem:bern_bound}]
To ease the notation, throughout the proof we consider the unconditional case, i.e. $\mathcal{G}_N$ is
trivial, so that $V$ is centered, $B_N$ is a constant, $A$ is a fixed
countable subset of $\mathbb{R}^N$. This is w.l.o.g., because the constants $C_1,C_2$ obtained below depend neither on $N$, nor on the law of
$V$, nor on $A$. Indeed, $V$ takes values in $\mathbb{R}^N$, so it has a
regular conditional distribution $\kappa(\omega,dv)$ given $\mathcal{G}_N$
\citep[Theorem 6.3]{kallenberg2002foundations}. Since the vectors $a(f)$ are
$\mathcal{G}_N$-measurable and $\varepsilon$ is independent of
$\mathcal{G}_N$, by the disintegration theorem
\citep[Theorem 6.4]{kallenberg2002foundations} the two conditional
expectations in \eqref{eq:bern_bound} are, for almost every $\omega$,
\[
\int \sup_{f\in\mathcal{F}}\Bigl|\sum_{i=1}^N v_i\,a_i(f)(\omega)\Bigr|^p
\kappa(\omega,dv)
\qquad\text{and}\qquad
\E_{\varepsilon}\sup_{f\in\mathcal{F}}\Bigl|\sum_{i=1}^N \varepsilon_i\,
a_i(f)(\omega)\Bigr| ,
\]
that is, the corresponding quantities for a random vector with law
$\kappa(\omega,\cdot)$ and the fixed set $\{a(f)(\omega):f\in\mathcal{F}\}$.
Next, for a.e. $\omega$ the law $\kappa(\omega,\cdot)$ satisfies
the hypotheses of the unconditional statement with the constants $M$ and
$B_N(\omega)$. It is supported on $[-M,M]^N$ and centered, because
$\Vert V\Vert_\infty\le M$ and $\E[V|\mathcal{G}_N]=0$ a.s. It satisfies the
subgaussian bound for all $a\in\mathbb{R}^N$: \Cref{def:subg} gives the
bound for each fixed $a$ outside a null set that may depend on $a$; the
union of these null sets over $a\in\mathbb{Q}^N$ is a null set, and outside
of it the bound extends from rational to all $a$ by continuity. Applying the unconditional statement for each such $\omega$ gives \eqref{eq:bern_bound} almost surely.\\
    \\
    Since $|T|<\infty$ and $T\subset \mathbb{R}^N$ so that its elements are square-summable, by the Latała-Bednorz theorem (see \citet{bednorz2014boundedness} and Theorem 6.2.8 in \citet{talagrand2022upper}) there is a decomposition $T \subset T_1 + T_2$ and a universal constant $L$ such that $ \sup_{u \in T_1}\Vert u\Vert_1 \le L b(T)$ and $g(T_2) \le L b(T)$, where $g$ and $b$ denote Gaussian and Rademacher complexity, respectively. For any $t\in T$, write $t = u_t + k_t, u_t\in T_1, k_t\in T_2$, and set
    \[
    U = \{u_t - u_0, t\in T\},\quad K = \{k_t - k_0, t\in T\}.
    \]
    Since $u_0 + k_0 = 0$, for any $t$ we can write $t = u_t - u_0 + k_t - k_0$, i.e. $T \subset U + K$.   
    Split the $\Vert \cdot \Vert_{p,\mathcal{F}}$ seminorm of $f \mapsto \sum_i V_i a_i(f)$ into 2 terms using the same argument as in \Cref{lem:sup_norm_triangle}:
\begin{equation}\label{eq:bern_proc_decomp}
        \left(\E\max_{f\in\mathcal{F}}\left|\sum_i V_i a_i(f)\right|^p\right)^{1/p} = \left(\E\left|\max_{t\in T}\sum_i V_i t_i \right|^p\right)^{1/p} \le \left(\E\left|\max_{t\in U}\sum_i V_i t_i \right|^p\right)^{1/p}  + \left(\E\left|\max_{t\in K}\sum_i V_i t_i \right|^p\right)^{1/p}.
\end{equation}
    Since $\Vert V\Vert_{\infty} \le M$, by the triangle inequality and the $T_1$ bound, we have 
    \begin{equation}\label{eq:u_part_max_ineq}
               \left|\sup_{t\in U}\sum_i V_i t_i\right| \le \sup_{t\in U}\sum_i \left|V_i t_i\right| \le \Vert V\Vert_{\infty}\sup_{t\in U}\sum_i |t_i| \le 2M L b(T).
    \end{equation}
    The RHS is deterministic, so the same bound will hold for the first term in \ref{eq:bern_proc_decomp}. As for the second term, the process $a \mapsto \sum_i V_i a_i$ is subgaussian for the metric $d(t,s)=\sqrt{2}B_N\Vert t - s\Vert_2$. Additionally, because $0\in K$ and so $\sum_i V_i 0 = 0$, Theorem 3.1 from \citet{dirksen2015tail} gives 
    \begin{equation}\label{eq:k_part_max_ineq}
         \left(\E\left|\max_{t\in K}\sum_i V_i t_i \right|^p\right)^{1/p} \le C_0 \gamma_2(K,d) + 2\sup_{t \in K}\left(\E \left|\sum_i V_i t_i\right|^p\right)^{1/p},
    \end{equation}
    for a universal constant $C_0$, where $\gamma_2$ is the generic chaining $\gamma$-functional (see \citet{talagrand2022upper}); here, working with $K$ instead of $T_2$ is necessary because Theorem 3.1 is formulated in terms of deviations of a process from its value at some fixed point, and if one uses $K$, then the latter value is zero.
    First, $\gamma_2(K,d) = \sqrt{2}B_N\gamma_2(K, d')$, where $d'(t,s) = (\E (G_t - G_s)^2)^{1/2}=\Vert t - s\Vert_2$ for the canonical Gaussian process $G_t = \sum_i g_i t_i$. Thus, by the Gaussian majorizing measure theorem (Theorem 2.10.1 from \citet{talagrand2022upper}) we get 
    \[
    \gamma_2(K,d) = \sqrt{2}B_n \gamma_2(K,d') \le \sqrt{2}B_ND g(K) \le \sqrt{2}B_NDg(T_2),
    \]
    for a universal constant $D$, where the last inequality follows from invariance of $g(\cdot)$ w.r.t. translations (Proposition 7.5.2 from \citet{Vershynin_2026}) and $K \subset T_2 - k_0$.\\
    \\
    Next, $\sum_i V_i t_i$ is subgaussian with variance proxy $B_n^2 \Vert t\Vert_2^2$, so $(\E |\sum_i V_i t_i|^p)^{1/p} \le C_1 B_n\sqrt{p}\Vert t \Vert_2$ for a universal constant $C_1$ (Proposition 2.5.2 from \citet{Vershynin_2026}). Because $0 \in K$, we have $\Vert t \Vert_2 \le \text{diam}(K, \Vert \cdot \Vert_2)$ and by Lemma 2.1 from \citet{bednorz2014boundedness} $\text{diam}(K,\Vert \cdot \Vert_2) \le 4b(K)$. Finally, since $b(K) \le \sqrt{0.5\pi}g(K)\le\sqrt{0.5\pi}g(T_2)$, \eqref{eq:k_part_max_ineq} and the bound on $g(T_2)$ imply
    \[
    \left(\E\left|\max_{t\in K}\sum_i V_i t_i \right|^p\right)^{1/p} \le B_N(C_1 \sqrt{p} + C_0) b(T).
    \]
    Combining the display above with \eqref{eq:u_part_max_ineq} gives
    \[
     \left(\E\max_{f\in\mathcal{F}}\left|\sum_i V_i a_i(f)\right|^p\right)^{1/p} \le (B_N(C_1 \sqrt{p} + C_0) + 2ML) b(T).
    \]
If $\mathcal{F}$ is countably infinite, take a sequence $\{\mathcal{F}_k\}_k$ such that each $\mathcal{F}_k$ is finite and $\mathcal{F}_k \uparrow \mathcal{F}$. The result then follows by the monotone convergence theorem. 

\end{proof}

The proof of \Cref{prop:growth_actual} rests on the following lemma:
\begin{lemma}\label{lem:growth}
Let $\mathfrak{r}_N$ have comparison coefficient $C_N$.
\begin{sublemma}
\item \label{lem:growth_GC} If $C_N=o_{\Prob}(\sqrt N)$ and $\mathcal{F}$ is $P$-Glivenko--Cantelli with an
integrable envelope, then $\|\Prob_N^\pi-\Prob_N\|_{\mathcal{F}}\to0$ in
$\Prob_{\mathfrak{r}_N}$-probability.
\item\label{lem:growth_donsker} If $C_N=O_{\Prob}(1)$, $\mathcal{F}$ is $P$-Donsker and
$\sup_{f}|Pf|<\infty$, then for every $\delta_N\downarrow0$,
$\|\G_N^\pi-\G_N\|_{\mathcal{F}_{\delta_N,2}}\to0$ in $\Prob_{\mathfrak{r}_N}$-probability.
\end{sublemma}
\end{lemma}

\begin{proof}
     First, consider \Cref{lem:growth_donsker}. To ease the notation, we drop the design subscript, e.g. write $\Prob$ in place of $\Prob_{\mathfrak{r}_N}$. Note that $(\G^{\pi}_N - \G_N)f = N^{-1/2}\sum_{i=1}^N (\frac{\xi_i}{\pi_i} - 1)f(Y_i)$. Let $\mathcal{A}_N = \sigma(Z^{(N)}, Y^{(N)})$. Let $\epsilon,K>0$ and take any $\delta_N \downarrow 0$. Because $\sup_{f\in\mathcal{F}}|Pf|<\infty$, $\mathcal{F}$ being $P$-Donsker implies $(\mathcal{F},L_2(P))$ is totally bounded, so it suffices to prove equicontinuity of $\G^{\pi}_N$ in $L_2(P)$ \citep[Problem 2.1.2]{van2023weak}. For a class $\mathcal{H}$, by taking $a_i(h) = h(Y_i)$ in \Cref{def:rcc}
   \begin{flalign}
       \Prob(\Vert \G^{\pi}_N - \G_N \Vert_{\mathcal{H}} > \epsilon) &= \E (\mathbf{1}_{C_N > K} + \mathbf{1}_{C_N \le K})\Prob(\Vert \G^{\pi}_N - \G_N \Vert_{\mathcal{H}} > \epsilon \mid \mathcal{A}_N)\nonumber\\
       &\le \Prob(C_N > K) + \E\mathbf{1}_{C_N \le K}\epsilon^{-1}C_N\E\left[\left.\left\Vert N^{-1/2}\sum_{i=1}^N \varepsilon_ih(Y_i)\right\Vert_{\mathcal{H}} \right| \mathcal{A}_N\right]\nonumber\\
       &\le  \Prob(C_N > K) + \epsilon^{-1}K(2\E \Vert \G_N\Vert_{\mathcal{H}} + \sup_{h \in \mathcal{H}}|Ph|),\label{eq:proc_comp}
   \end{flalign}
   where the last inequality is via desymmetrization. Note that  subgaussianity of the design vector also holds conditional on $\mathcal{A}_N$, due to the conditional independence of $\xi^{(N)}$ and $Y^{(N)}$. The result then follows by taking $\mathcal{H} = \mathcal{F}_{\delta_N,2}$, using Cauchy-Schwarz inequality for $\sup_{h \in \mathcal{F}_{\delta_N,2}}|Ph| \le \delta_N$, $C_N = O_{\Prob}(1)$ and Lemma 2.3.11 from \citet{van2023weak}.\\
   \\
   Now consider \Cref{lem:growth_GC}. Let $f \in \mathcal{F}$, $M,K,\epsilon>0$. The same arguments as above with $\mathcal{H} = \{f\mathbf{1}_{F\le M}\}$  yield
\begin{flalign*}
        \Prob(|(\Prob^{\pi}_N - \Prob_N)f\mathbf{1}_{F\le M}|>\epsilon) &\le \Prob(C_N > K\sqrt{N}) +     \epsilon^{-1}K\sqrt{N}\E\left[\left| \sum_{i=1}^N \varepsilon_if\mathbf{1}_{F\le M}|\right| \mathcal{A}_N\right] 
        \\
        &\le \Prob(C_N > K\sqrt{N})  +  \epsilon^{-1}KM.
\end{flalign*}
    It follows from \Cref{ass:bound_zero} that $|(\Prob^{\pi}_N - \Prob_N)f\mathbf{1}_{F> M}| \le \pi_0^{-1} \Prob_N|F\mathbf{1}_{F> M}|$, which in turn gives
    \begin{flalign*}
         \Prob(|(\Prob^{\pi}_N - \Prob_N)f|>2\epsilon) &\le 
         \Prob(|(\Prob^{\pi}_N - \Prob_N)f\mathbf{1}_{F\le M}|>\epsilon) +
         \Prob(\Prob_N|F\mathbf{1}_{F> M}|>\pi_0\epsilon)\\
         &\le \Prob(C_N > K) +  3\epsilon^{-1}KM + 2(\epsilon\pi_0)^{-1}P|F\mathbf{1}_{F> M}|.
    \end{flalign*}
    Taking $N\to\infty$, then $K\downarrow0$ and $M\to\infty$ establishes $(\Prob^{\pi}_N - \Prob_N)f = o_{\Prob}(1)$.
    Now, $\mathcal{F}$ being $P$-Glivenko-Cantelli with an integrable envelope $F$ implies that  $\mathcal{H} \equiv \{|f-g|: f,g\in\mathcal{F}\}$ is $P$-Glivenko-Cantelli (Theorem 3 from \citet{van2000preservation}; $\mathcal{H}$ has envelope $2F$). Thus, by using $|(\Prob^{\pi}_N - \Prob_N)f| \le \pi_0^{-1} \Prob_N|f|$ we obtain
    \begin{flalign*}
        \Vert\Prob^{\pi}_N - \Prob_N\Vert_{\mathcal{F}_{\delta_N,1}} \le \pi_0^{-1} \sup_{h \in \mathcal{F}_{\delta_N,1}}\left|N^{-1}\sum_{i=1}^N (|h(Y_i)| - P|h|) + P|h|\right| \le \pi_0^{-1}(\Vert \Prob_N - P\Vert_{\mathcal{H}} + \delta_N),
    \end{flalign*}
where $\mathcal{F}_{\delta,1} = \{f-g: f,g\in\mathcal{F}, \Vert f-g \Vert_1 \le \delta\}$. This establishes equicontinuity of $\Prob^{\pi}_N - \Prob_N$ with respect to $L_1(P)$. Because $(\mathcal{F},L_1(P))$ is totally bounded \citep[Problem 2.4.11]{van2023weak} and the marginals of $\Prob^{\pi}_N - \Prob_N$ converge in probability to zero, we have 
\[
\Prob^{\pi}_N - \Prob_N \weakto 0
\]
as a process in $\ell^{\infty}(\mathcal{F})$, which implies   $\Vert \Prob^{\pi}_N - \Prob_N\Vert_{\mathcal{F}} = o_{\Prob}(1)$.
\end{proof}

\begin{proof}[\Cref{prop:growth_actual}]
     \Cref{prop:growth_GC_actual} follows from \Cref{lem:growth_GC} by using the decomposition $\Prob^{\pi} - P = \Prob^{\pi} - \Prob_N + \Prob_N - P$.   
    \Cref{prop:growth_donsker_actual} follows by \Cref{lem:growth_donsker} and Lemma 2.3.11 from \citet{van2023weak}.
    
\end{proof}

\begin{proof}[\Cref{lem:suff}]

Let $V_i=(\xi_i-\pi^{\mathfrak{r}_N}_i)/\pi_i$ and $m_i=(\pi^{\mathfrak{r}_N}_i-\pi_i)/\pi_i$, so 
\[
W_i \equiv \frac{\xi_i}{\pi_i} - 1 = V_i + m_i, \quad i=1,\dots,N.
\]
We note that $\|V\|_\infty\le\pi_0^{-1}$, and by conditional
independence $V$ is centered and subgaussian conditional on $\mathcal{A}_N$ under $\mathfrak{r}_N$, with the same $B_N$ as in the statement of the lemma. Let
\[
X_A=\sup_{a\in A}\left|\sum_{i=1}^NV_ia_i\right|,\quad b_{\text{abs}}(A)\equiv \E_\varepsilon\sup_{a\in A}\left|\sum_{i=1}^N\varepsilon_ia_i\right| = b(\{0\}\cup A \cup -A).
\]
For a single vector, $\|a\|_2\le\sqrt3\,\E|\sum_i\varepsilon_ia_i|$ (e.g. Lemma 2.2 from \citet{han2026correctionscomplexsamplingdesigns}), so
\begin{equation}\label{eq:diff_incl_prob}
    \sup_{a\in A}\left|\sum_{i=1}^Nm_ia_i\right|\le\sqrt3\,\|m\|_2b_{\text{abs}}(A)
\end{equation}
Thus, \Cref{lemma:transfer_simple} follows from \ref{eq:diff_incl_prob} and \Cref{lem:bern_bound} with $p=1$, $\mathcal{G}_N = \mathcal{A}_N$.
As for \Cref{lemma:kl_transfer}, using \Cref{lem:bern_bound} simultaneously for all $p\ge1$ with  $\mathcal{G}_N = \mathcal{A}_N$ gives
\[
\E_{\mathfrak{r}_N}\exp\left(\frac{X_A^2}{K_A^2}\right)\le2
\]
by the moment bounds definition of $\psi_2$ norm, where $K_A = C(\pi_0^{-1}+B_N)b_{\text{abs}}(A)$. Donsker-Varadhan variational formula implies
\[
\E_{\mathfrak{p}_N}X_A^2 \le K_A^2\left(d_N + \E_{\mathfrak{r}_N}\exp\left(\frac{X_A^2}{K_A^2}\right)\right) \le K_A^2(d_N + 2), 
\]
so by Cauchy-Schwarz inequality $\E_{\mathfrak{p}_N}X_A \le K_A \sqrt{d_N + 2}$, where $d_N = D_{KL}(\mathfrak{p}_N(\cdot,Z^{(N)})\,\|\,\mathfrak{r}_N(\cdot,Z^{(N)}))$. To get the bound on $W$, we note that 
\[
\Vert m \Vert_2 = \Vert \E_{\mathfrak{p}_N} V\Vert_2 = \sup_{\Vert u \Vert_2 = 1}\E_{\mathfrak{p}_N} \sum_{i=1}^N V_i u_i,
\]
so by repeating the same steps as above but with $\sum_{i=1}^N V_i u_i, \Vert u \Vert_2 = 1$ in place of $X_A$ and using subgaussianity of $V$ under $\mathfrak{r}_N$ we get $\Vert m \Vert_2 \le \sqrt{d_N + 2}B_N C$, which concludes the proof by \Cref{eq:diff_incl_prob}. 
\end{proof}

\begin{proof}[\Cref{cor:ctg}]
    By Le Cam's first lemma, $T_N \to 0$ in $\Prob_{\mathfrak{r}_N}$ probability implies $T_N \to 0$ in $\Prob_{\mathfrak{p}_N}$ probability \citep[Lemma 6.4]{vaart2000asymptotic}. Thus, GC part follows from \Cref{lem:growth_GC} by taking $T_N = \Vert \Prob^{\pi}_N - P\Vert_{\mathcal{F}}$, and Donsker part follows from \Cref{lem:growth_donsker} by taking $T_N = \Vert \G^{\pi}_N - \G_N\Vert_{\mathcal{F}_{\delta_N,2}}$, repeating the same arguments as in \Cref{prop:growth_actual}.
\end{proof}
\begin{proof}[\Cref{prop:ctgsuff}]
    We first introduce some notation, following \citet[Section 9-10]{shiryaev2016probability}. For probability measures $P,\tilde P$ dominated by $Q$, with $z=dP/dQ$ and $\tilde z=d\tilde P/dQ$, the Hellinger integral of order $\alpha\in(0,1)$ is $H(\alpha;P,\tilde P)=\E_Qz^{\alpha}\tilde z^{1-\alpha}$. We can always take $Q = 0.5 (P + \tilde{P})$, and it can be shown that the integral does not depend on the choice of the dominating measure \citet[ Lemma 3.1, Section 9]{shiryaev2016probability}. \citet[ Theorem 1, Section 10]{shiryaev2016probability} establishes that $\Prob_{\mathfrak{p}_N} \triangleleft \Prob_{\mathfrak{r}_N}$ is equivalent to $\lim_{\alpha\downarrow0}\liminf_nH(\alpha;\Prob_{\mathfrak{r}_N}, \Prob_{\mathfrak{p}_N})=1$. To formulate the result in terms of Rényi divergence, note that
    \[
    D_{\alpha}(P\Vert \tilde{P}) = \frac{1}{\alpha - 1} \log H(\alpha, P, \tilde{P})
    \]
    by the definition of $D_{\alpha}$. Thus, contiguity is equivalent to 
    \[
    \lim_{\alpha\downarrow0}\limsup_{n\to\infty}D_{\alpha}(\Prob_{\mathfrak{r}_N} \Vert \Prob_{\mathfrak{p}_N})=0.
    \]
    By construction, both $\Prob_{\mathfrak{p}_N}$ and $\Prob_{\mathfrak{p}_N}$ are dominated by $\mu \times \Prob_{(Y,Z)}$ where $\mu$ is the counting measure on $\mathcal{S}^N$, and have densities $\mathfrak{p}_N(s,z)$ and $\mathfrak{r}_N(s,z)$ respectively.
    Thus, Hellinger's integral can be computed as
    \[
    H(\alpha;\Prob_{\mathfrak{r}_N}, \Prob_{\mathfrak{p}_N}) = \E h_N(\alpha, Z^{(N)}), \quad h_N(\alpha,Z^{(N)}) = \sum_{s\in\mathcal{S}_N} \mathfrak{r}^{\alpha}_N(s,Z^{(N)}) \mathfrak{p}^{1-\alpha}_N(s,Z^{(N)}).
    \]
    Define Rényi divergence between designs as 
    \[
    D_{\alpha}(\mathfrak{r}_N(\cdot,Z^{(N)})\Vert \mathfrak{p}_N(\cdot,Z^{(N)})) \equiv D_{\alpha}(\mathfrak{r}_N\Vert \mathfrak{p}_N)(Z^{(N)}) = \frac{1}{\alpha - 1}\log h_N(\alpha, Z^{(N)}),
    \]
    so $1-h_N\equiv 1-h_N(\alpha, Z^{(N)}) = 1-\exp((\alpha - 1) D_{\alpha}(\mathfrak{r}_N\Vert \mathfrak{p}_N)(Z^{(N)})) \equiv 1-\exp((\alpha - 1) D_N)$. Then for $\alpha \le 0.5$ and $\epsilon \in (0,1)$
    \[
    \E (1-h_N) \le \epsilon + \Prob(D_N > \epsilon),\quad \Prob(D_N > \epsilon) \le \frac{ \E (1-h_N)}{1-\exp(-0.5\epsilon)}
    \]
    because $1-\exp((\alpha - 1) D_N) \le \min\{1,D\}$. Formulations in terms of Hellinger integral as in \citet{shiryaev2016probability} and in terms of Rényi divergence as in the statement of this proposition are thus equivalent, which establishes \Cref{prop:ctg_renyi}. Using skew symmetry and monotonicity of Rényi divergence (e.g. \citet{van2014renyi})
    \[
    D_{\alpha}(\mathfrak{r}_N\Vert \mathfrak{p}_N)(Z^{(N)}) = \frac{\alpha}{1-\alpha} D_{1-\alpha}(\mathfrak{p}_N\Vert \mathfrak{r}_N)(Z^{(N)}) \le \frac{\alpha}{1-\alpha}d_N,
    \]
    where $d_N = D_{KL}(\mathfrak{p}_N\Vert \mathfrak{r}_N)(Z^{(N)}) = \lim_{\alpha \uparrow 1} D_{\alpha}(\mathfrak{p}_N\Vert \mathfrak{r}_N)(Z^{(N)})$, the last equality is  Theorem 5 from \citet{van2014renyi}, so \Cref{prop:ctg_kl} also holds.
\end{proof}

\begin{proof}[\Cref{th:findim}]
    Take $f \in \mathcal{H}$. First, by \citet[1.13.1 Theorem]{van2023weak}, conditional weak convergence, in probability, is equivalent to
    \begin{equation}\label{eq:dn_conv}
        \E [e^{i tD_N(f)}|Z^{(N)}] - e^{-\frac{1}{2}t^2 K_2(f,f)} = o_{\Prob}(1)
    \end{equation}
    for every $t \in \R$. Consider the following decomposition of $\G^{\pi}_N$:
   \begin{flalign*}
       \G^{\pi}_N &= \frac{1}{\sqrt{N}}\sum_{i=1}^N \frac{\xi_i}{\pi_i}\left(f(Y_i) - \mu_f(Z_i)\right) + \frac{1}{\sqrt{N}}\sum_{i=1}^N \left(\frac{\xi_i}{\pi_i}-1\right)\mu_f(Z_i) + \frac{1}{\sqrt{N}}\sum_{i=1}^N (\mu_f(Z_i) - Pf)\\
       &\equiv R_N(f) + D_N(f) + A_N(f).
   \end{flalign*}
   Set $\mathcal{C}_n = \sigma(\xi^{(N)},Z^{(N)})$ and $r_{i,N} = N^{-1/2}\pi_i^{-1}\xi_i(f(Y_i) - \mu_f(Z_i))$. Because $\xi^{(N)}\independent Y^{(N)}|Z^{(N)}$, $(r_{i,N})_{i=1}^N$ are independent and centered conditionally on $\mathcal{C}_N$, and $\E r_{i,N}^2 \le N^{-1}\pi_0^{-2}\E \sigma_{f,f}(Z_i) < \infty$.  
   By \ref{findim_lln} and standard WLLN, its conditional variance converges to
   \[
   s_N^2(f) = \frac{1}{N}\sum_{i=1}^N \frac{\xi_i^2}{\pi_i^2}\V(f(Y_i)|Z_i) \equiv \frac{1}{N}\sum_{i=1}^N \frac{\xi_i^2}{\pi_i^2} \sigma_{f,f}(Z_i) \overset{\Prob}{\to} K_1(f,f) + \E\sigma_{f,f}(Z).
   \]
   Pick $\epsilon > 0$. Then
   \[
   L_N = \sum_{i=1}^N \E [r^2_{i,N} \mathbf{1}_{|r_{i,N}| > \epsilon} | \mathcal{C}_N] \le \frac{1}{N\pi_0^2}\sum_{i=1}^N 
   \E[(f(Y_i) - \mu_f(Z_i))^2 \mathbf{1}_{\{|f(Y_i) - \mu_f(Z_i)| > \epsilon\pi_0 \sqrt{N}\}}|\mathcal{C}_N],
   \]
   which implies
   \[
   \E L_N \le \pi_0^{-2}\E (f(Y_i) - \mu_f(Z_i))^2 \mathbf{1}_{\{|f(Y_i) - \mu_f(Z_i)| > \epsilon\pi_0 \sqrt{N}\}}.
   \]
   Since $\E (f(Y_i) - \mu_f(Z_i))^2 = \E \sigma_{f,f}(Z_i) < \infty$, by monotone convergence the RHS goes to zero as $N \to \infty$, which implies $ L_N = o_{\Prob}(1)$. Thus, by conditional Lindeberg-Feller theorem \citep[Proposition 9.5.9]{cappe2005inference} for $K_1(f,f) + \E \sigma_{f,f}(Z)) > 0 $  we get
  \begin{equation}\label{eq:rn_conv}
          \E [e^{i tR_N(f)}\mid \mathcal{C}_N] - e^{-\frac{1}{2}t^2 (K_1(f,f) + \E \sigma_{f,f}(Z))} = o_{\Prob}(1)
  \end{equation}
   for every $t \in \R$. When $K_1(f,f) + \E \sigma_{f,f}(Z) = 0$, by writing a second-order expansion
   \[
   \left|\E [e^{i tR_N(f)}\mid \mathcal{C}_N] - 1 \right| \le -\frac{t^2}{2}(s_N^2(f) + o(1)) = o_{\Prob}(1),
   \]
   so in either case \eqref{eq:rn_conv} holds. Note that convergences in \eqref{eq:rn_conv} and \eqref{eq:dn_conv} can be upgraded to $L_1$ because both exponentials are bounded by 1 in absolute value (e.g. \citet[Theorem 4.6.3]{durrett2019probability}). Thus, using this observation and boundedness of exponentials we get 
   \begin{flalign*}
        \E [e^{i t \G_N^{\pi}(f)}] &= \E[e^{itA_N(f)}\E\{\E[e^{itR_N(f)} e^{itD_N(f)}|\mathcal{C}_N]|Z^{(N)}\}]\\
        &=e^{-\frac{1}{2}t^2 (K_1(f,f) + \E \sigma_{f,f}(Z))}\E[e^{itA_N(f)}
        \E[ e^{itD_N(f)}|Z^{(N)}]] + o(1)\\
        &=e^{-\frac{1}{2}t^2 (K_1(f,f) + \E \sigma_{f,f}(Z) + K_2(f,f))}\E e^{itA_N(f)} + o(1)\\
        &=e^{-\frac{1}{2}t^2 (K_1(f,f) + \E \sigma_{f,f}(Z) + K_2(f,f) + \V \mu_f(Z))} + o(1).
   \end{flalign*}
   Finally, we note that $\E \sigma_{f,f}(Z) +  \V \mu_f(Z) \equiv \E \V [f(Y)|Z] + \V \E [f(Y)|Z] = Pf^2 - (Pf)^2$, which establishes weak convergence for a fixed function $f$ to a normal distribution with covariance $V$ as specified in the statement. For any $k\in\mathbb{N}$, $\alpha_j\in \R$ and $f_j \in \mathcal{H}, j=1,\dots,k$ we have
   \[
   \sum_{j=1}^k\alpha_j\G_N^{\pi}(f_j) = \G_N^{\pi}\left(\sum_{j=1}^k\alpha_jf_j\right),
   \]
   and $\sum_{j=1}^k\alpha_jf_j \equiv f \in \mathcal{H}$ because $\mathcal{H}$ is a linear subspace, so the same convergence result applies. Because $K_1$ and $K_2$ are bilinear, by Cramer-Wold device $(\G^{\pi}_Nf_j)_{j=1}^k$ converge to a multivariate normal with covariance $V$, which concludes the proof.    
\end{proof}

\begin{lemma}\label{lem:sup_p_convexity}
    For $p\ge1$, let $\Phi: \ell^{\infty}(\mathcal{F}) \to \mathbb{R}_{+}$ be defined as $\Phi(G) = \sup_{f\in\mathcal{F}}|G_f|^p$. Then $\Phi$ is convex.
\end{lemma}
\begin{proof}
    Let $\lambda \in (0,1), G,G' \in \ell^{\infty}(\mathcal{F})$. Then 
    \begin{flalign*}
        \Phi(\lambda G + (1-\lambda) G') &= \sup_{f\in\mathcal{F}}|\lambda G_f + (1-\lambda) G'_f|^p \le \sup_{f\in\mathcal{F}}\lambda| G_f|^p + (1-\lambda) |G'_f|^p\\ &\le  \lambda \sup_{f\in\mathcal{F}}| G_f|^p + (1-\lambda)\sup_{f\in\mathcal{F}}| G'_f|^p \equiv \lambda \Phi(G) + (1-\lambda)\Phi(G'),
    \end{flalign*}
    where the first inequality is due to convexity of $x\mapsto |x|^p$.
\end{proof}

\section{Proofs for Section \ref{sec:examples}}\label{app:examples}

\begin{proof}[\Cref{prop:neg_ass}]
    Take $\lambda > 0, a \in \mathbb{R}^N$. Let $I_+ = \{i:a_i\ge 0\}$, $I_- = [N]\setminus I_+$. Then
    \[
    \sum_i \left(\frac{\xi_i}{\pi_i}-1\right)a_i = \sum_{i\in I_+}(\xi_i - \pi_i)\frac{a_i}{\pi_i} + \sum_{i\in I_-}(\xi_i - \pi_i)\frac{a_i}{\pi_i} \equiv V_+ + V_-. 
    \]
    For the positive part, using the same argument as in Theorem 2 from \citet{bertail2016sharp} conditionally on $Z^{(N)}$, we have
    \begin{flalign*}
          \E \exp(\lambda V_{+}) =\E \exp\left(\lambda \sum_{i\in I_+}(\xi_i - \pi_i)\frac{a_i}{\pi_i}\right) 
    &=\E  \left[\exp\left(\lambda (\xi_{i_1} - \pi_{i_1})\frac{a_{i_1}}{\pi_{i_1}}\right) \exp\left(\lambda \sum_{i\in I_+\setminus\{i_1\}}(\xi_i - \pi_i)\frac{a_i}{\pi_i}\right)\right]\\
    &\le \E \exp\left(\lambda (\xi_{i_1} - \pi_{i_1})\frac{a_{i_1}}{\pi_{i_1}}\right) \E  \exp\left(\lambda \sum_{i\in I_+\setminus\{i_1\}}(\xi_i - \pi_i)\frac{a_i}{\pi_i}\right)\\
    &\le \prod_{i\in I_+} \E \exp\left(\lambda (\xi_{i} - \pi_{i})\frac{a_{i}}{\pi_{i}}\right) \le\prod_{i\in I_+} \exp\left(\frac{(\lambda a_i/\pi_0)^2}{8}\right)\\
    &=\exp\left(\frac{\lambda^2}{8\pi_0^2}\sum_{i\in I_+} a_i^2\right),
    \end{flalign*}
    where the last inequality follows from Hoeffding's lemma and \Cref{ass:bound_zero}. The same inequality applies to the negative part, due to \Cref{remark:neg_ass}. Thus, by the Cauchy-Schwarz inequality
    \begin{flalign*}
        \E \exp\left( \lambda \sum_i \left(\frac{\xi_i}{\pi_i}-1\right)a_i\right) 
    &= \E \exp(\lambda V_+)\exp(\lambda V_-) \le \sqrt{\E \exp(2\lambda V_+)\E \exp(2\lambda V_-)}
    &\le \exp\left(\frac{\lambda^2}{4\pi_0^2}\Vert a\Vert_2^2\right),
    \end{flalign*}
    i.e. \Cref{ass:subg} is satisfied with $B = (\sqrt{2}\pi_0)^{-1}$.
\end{proof}

\begin{proposition}
    Assume $\xi^{(N)}$ are generated from a rejective sampling design, let $(p_1,\dots,p_N), \sum_i p_i =n$ be the parameters of the associated canonical Poisson design. Assume first-order inclusion probabilities are such that $\sum_{i=1}^N \pi_i = n$, \Cref{ass:bound_zero} holds and there is a measurable function $e:\mathcal{Z}\to [0,1]$ such that $N^{-1}\sum_{i}|\pi_i - e(Z_i)| \to 0$ a.s. with $\E[ e(Z)(1-e(Z))] > 0$. Then \Cref{th:findim} applies with $\mathcal{H} = L_2(P)$ and
    \begin{flalign*}
        K_1(f,g) &= \E\left[\frac{1-e(Z)}{e(Z)}\sigma_{f,g}(Z)\right],\\
    K_2(f,g) &= \E\left[\frac{1-e(Z)}{e(Z)}\mu_f(Z)\mu_g(Z)\right] - \frac{\E\left[{1-e(Z)}\mu_f(Z)\right]\E\left[{(1-e(Z))}\mu_g(Z)\right]}{\E[e(Z)(1-e(Z))]}.
    \end{flalign*}
\end{proposition}
\begin{proof}
We begin with two preliminary observations: by assumed SLLN applied to $(\pi_0 - e(Z_i))_{+}$ we have $e(Z)\ge \pi_0$ a.s.. Next, for any bounded Lipschitz  $a: [0.5\pi_0, 1]\to\R$ and $h\in L_1(\Prob_Z)$ we have
\begin{equation}\label{eq:lln_paired}
    \frac{1}{N}\sum_{i=1}^N a(\pi_i)h(Z_i) \to \E[a(e(Z))h(Z)]
\end{equation}
almost surely. For bounded $h$  this follows by adding and subtracting $a(e(Z_i))h(Z_i)$, the Lipschitz bound and SLLN. For integrable $h$, truncating at $M$ bounds the limsup of absolute error by $2 \Vert a \Vert_{\infty} \E[|h(Z)|\mathbf{1}_{\{|h(Z)|>M}\}]\to0$.\\ 
\\
First, consider \ref{findim_lln}. By \ref{eq:lln_paired}, conditional mean of expression in \ref{findim_lln} converges, almost surely, to
\[
\E\left[\left.\frac{1}{N}\sum_{i=1}^N\left(\frac{\xi_i^2}{\pi_i^2}-1\right)\sigma_{f,f}(Z_i)\,\right| Z^{(N)}\right] = \frac{1}{N}\sum_{i=1}^N\frac{1-\pi_i}{\pi_i}\sigma_{f,f}(Z_i) \to K_1(f,f),
\]
while its conditional variance is 
\begin{flalign*}
    \V\left[\left.\frac{1}{N}\sum_{i=1}^N\left(\frac{\xi_i^2}{\pi_i^2}-1\right)\sigma_{f,f}(Z_i)\,\right| Z^{(N)}\right] &= \frac{1}{N^2}\E\left[\left.\left(\sum_{i=1}^N\frac{\sigma_{f,f}(Z_i)}{\pi_i^2}(\xi_i - \pi_i)\right)^2\,\right| Z^{(N)}\right]\\
&=\frac{1}{N^2}\sum_{1\le i,j\le N}\frac{\sigma_{f,f}(Z_i)\sigma_{f,f}(Z_j)}{\pi_i^2\pi_j^2}(\pi_{i,j} - \pi_i \pi_j)\\
&\le\frac{1}{N^2}\sum_{i=1}^N \frac{\sigma^2_{f,f}(Z_i)}{\pi_i^4}\pi_i(1-\pi_i)\\
&\le \frac{\max_{i\le N}\sigma_{f,f}(Z_i)}{4\pi_0^4N} \frac{1}{N}\sum_{i=1}^N\sigma_{f,f}(Z_i) \to 0
\end{flalign*}
where the first inequality is due to $\sigma_{f,f}(Z_i)\ge 0$ and $\pi_{i,j}\le \pi_i \pi_j, i\neq j$ (by conditional negative association, which is shown in the main text). Convergence holds by SLLN (since $E\sigma_{f,f}(Z_i) \le Pf^2 < \infty$) and $ N^{-1}\max_{i\le N}\sigma_{f,f}(Z_i) \to 0$ a.s., by \citet[Lemma 11.2]{owen2001empirical}. 
\\
\\
Next, consider \ref{findim_conv}. We verify that conditional CLT for HT under Poisson conditional sampling of \citet{pasquazzi2019functional} applies. Since $N^{-1}\sum_{i=1}^N\pi_i(1-\pi_i)\to \E [e(Z)(1-e(Z))] > 0$ a.s., Result 1 from \citet{pasquazzi2019functional} implies $\max_{i\le N}|p_i - \pi_i| \to 0$ a.s.. As a consequence, $N^{-1}d_N' \equiv N^{-1}\sum_{i=1}^Np_i (1-p_i) \to \E [e(Z)(1-e(Z))]$ almost surely. Furthermore, by \citet[Lemma 1]{ruetz2022non}, $\min_{i\le N}p_i \ge \pi_0/2$, and thus \eqref{eq:lln_paired} also holds with $p_i$ in place of $\pi_i$, by the Lipschitz bound and the strong law applied to $|h|$.\\
\\
Next, define
\[
T_N(f) = \frac{1}{d_N'}\sum_{i=1}^N (1-p_i)\mu_f(Z_i)
\]
if $d_N' > 0$ and $0$ otherwise. For every $N$ we hence have
\begin{equation}\label{eq:t_N_def}
    d_N'T_N(f) = \sum_{i=1}^N (1-p_i)\mu_f(Z_i)
\end{equation}
because $d_N' = 0$ implies $p_i = 1$ for all $i$. Then \eqref{eq:lln_paired} and \eqref{eq:t_N_def} imply
\begin{flalign*}
    \frac{1}{N}\sum_{i=1}^N \frac{1-p_i}{p_i}(\mu_f(Z_i) - T_N(f)p_i)^2 &= 
\frac{1}{N}\sum_{i=1}^N \frac{1-p_i}{p_i}\mu_f^2(Z_i) - \frac{2T_N(f)}{N}\sum_{i=1}^N(1-p_i)\mu_f(Z_i) + \frac{d_N'}{N}T_N^2(f)\\
&=\frac{1}{N}\sum_{i=1}^N \frac{1-p_i}{p_i}\mu_f^2(Z_i) - \frac{d_N'}{N}T_N^2(f)\\
&\overset{a.s.}{\to}\E\left[\frac{1-e(Z)}{e(Z)}\mu_f^2(Z)\right] - \frac{(\E[(1-e(Z))\mu_f(Z)])^2}{\E [e(Z)(1-e(Z))]}\\
&\equiv K_2(f,f).
\end{flalign*}
Note that both $\mu_f^2$ and $\mu_f$ are integrable because $\E \mu_f^2 \le Pf^2 < \infty$. Thus, by Remark 3 and Lemma 2 from \citet{pasquazzi2019functional}, we get that $D_N(f)$ converges to $\mathcal{N}(0,K_2(f,f))$ weakly, almost surely. Finally, if we assume $\Delta_N \equiv N^{-1}\sum_{i=1}^N |\pi_i - e(Z_i)| = o_{\Prob}(1)$, then for any subsequence there is a further subsequence $N_k$ such that $\Delta_{N_k}\overset{a.s.}{\to}0$, so $D_{N_K}(f)$ converges to a gaussian limit weakly, a.s., so by applying the subsequence characterization of convergence in probability once again we get that $D_N(f)$ converges weakly, in probability. 

\end{proof}

\begin{proposition}
    Let $\bar{\xi}^{(N)} = (\xi^{(N)} + 1)/2$, where $\xi^{(N)}\in \{-1,1\}^N$  is the kernelized GSW allocation from \Cref{ex:gsw}. Then $\bar{\xi}^{(N)}$ is conditionally subgaussian with $B=\phi^{-1/2}$. 
\end{proposition}
\begin{proof}
     \citet{harshaw2024balancing}  showed that conditional on $Z^{(N)}$, the GSW allocation ${}_T\xi^{(N)} \equiv \xi^{(N)}$ has zero mean and $\E_{\xi} \exp(v'B_N\xi) \le \exp(0.5 \Vert v \Vert^2)$ for all $v \in \R^{2N}$, where
    \[
    B_N = (b_1,\dots, b_N) \in \R^{2N\times N},\quad b_i = (\sqrt{\phi} e_i', \sqrt{0.5(1-\phi)}m_i')',
    \]
    and $M_N = (m_1,\dots,m_N) \in \mathbb{R}^{N\times N}$ is obtained from the Cholesky factorization of $K_N$, i.e. $K_N = M_N'M_N$ . It can also be shown that $\Gamma_N = B_N'B_N$.\\  
    \\
    Let $\bar{\xi}^{(N)} = (\xi^{(N)} + 1)/2$. Then $\bar{\xi}^{(N)} \in [0,1]^{N}$ and $\xi_i = \frac{\bar{\xi}_i}{1/2} - 1= \frac{\bar{\xi}_i}{\pi_i} - 1$. Because $Y^{(N)}$ is not used to compute $\xi^{(N)}$ and hence $\bar{\xi}^{(N)}$, conditional independence holds. Finally, for any $a \in \R^N, \lambda > 0$, let $v = \lambda B_N \Gamma_N^{-1}a$. Then $v'B_N \xi = \lambda a'\Gamma_N^{-1}B_N'B_N \xi = \lambda a'\xi$ and 
    \[
    \Vert v \Vert^2_2 = \Vert \lambda B_N \Gamma_N^{-1} a\Vert^2_2 = \lambda^2 a'\Gamma_N^{-1} B_N'B_N \Gamma_N^{-1}a = \lambda^2a'\Gamma_N^{-1} a.
    \]
    Since $\Gamma_N = \phi I_N + 0.5 (1-\phi)K_N \succsim \phi I_N$, we have $\phi^{-1}I_N \succsim \Gamma_N^{-1}$ and hence 
    \begin{flalign*}
         \E_{\xi} \exp\left(\lambda \sum_i\left( \frac{\bar{\xi}_i}{\pi_i}-1\right) a_i\right) &= 
         \E_{\xi} \exp\left(v'B_N\xi\right) \le \exp\left(\frac{\Vert v \Vert_2^2}{2}\right)\\ &= \exp \left(\frac{\lambda^2 a'\Gamma_N^{-1}a}{2}\right) \le \exp \left(\frac{\lambda^2 \Vert a \Vert_2^2}{2\phi}\right).
    \end{flalign*}

\end{proof}

\end{document}